\documentclass[11pt,reqno]{amsart}
\usepackage[utf8]{inputenc}
\usepackage[T1]{fontenc}
\usepackage{amsmath,amssymb,amsthm}
\usepackage{booktabs}
\usepackage{enumitem}
\setlist[enumerate]{label=(\roman*), ref=(\roman*)}
\usepackage{graphicx}
\graphicspath{{fig/}}
\usepackage[margin=2.7cm]{geometry}
\usepackage{hyperref}
\usepackage{xcolor}

\makeatletter
\renewcommand\paragraph{\@startsection{paragraph}{4}{\z@}{\medskipamount}{-.5em}{\normalfont\bfseries}}
\makeatother
\newtheorem{theorem}{Theorem}[section]
\newtheorem{proposition}[theorem]{Proposition}
\newtheorem{lemma}[theorem]{Lemma}
\newtheorem{corollary}[theorem]{Corollary}

\theoremstyle{definition}
\newtheorem{definition}[theorem]{Definition}

\newcommand{\CUS}{\Subset}

\makeatletter \newcommand{\VEC}[2][r]{% originaler Name Spvek
  \gdef\@VORNE{1} \left(\hskip-\arraycolsep%
    \begin{array}{#1}\vekSp@lten{#2}\end{array}%
    \hskip-\arraycolsep\right)}

\def\vekSp@lten#1{\xvekSp@lten#1;vekL@stLine;} \def\vekL@stLine{vekL@stLine}
\def\xvekSp@lten#1;{\def\temp{#1}%
  \ifx\temp\vekL@stLine \else \ifnum\@VORNE=1\gdef\@VORNE{0} \else\@arraycr\fi%
  #1%
  \expandafter\xvekSp@lten \fi} \makeatother

  { \end{itemize} }
  { \end{enumerate} }

\usepackage{array}
\newcolumntype{L}{>{\displaystyle} l <{}}
\newenvironment{TC} {\left \{\begin{array}{LL}} {\end{array} \right.}

\newcounter{pcounter} 
 
\def\ED{\end{document}}

\newcommand{\IDEE}[1]{}

\newcommand{\HW}[1]{} %{\paragraph{Vorschlag für Uebungsaufgabe.}}

\newcommand{\CC}{{\mathcal C}}

\newcommand{\EE}{{\mathcal E}}
\newcommand{\FF}{{\mathcal F}}

\newcommand{\II}{{\mathcal I}}

\newcommand{\R}{\mathbb{R}}
\newcommand{\N}{\mathbb{N}}
\newcommand{\Z}{\mathbb{Z}}

\renewcommand{\phi}{\varphi}

\newcommand{\sig}{\sigma}

\newcommand{\Ome}{\Omega}

\def\XXint#1#2#3{{\setbox0=\hbox{$#1{#2#3}{\int}$}
\vcenter{\hbox{$#2#3$}}\kern-.5\wd0}}

\newcommand{\upref}[2]{\hspace{-0.8ex}\stackrel{\eqref{#1}}{#2}} % standard
\newcommand{\lupref}[2]{\hspace{0ex} \stackrel{\eqref{#1}}{#2}} % in line
\newcommand{\lupupref}[3]{\hspace{0ex}\stackrel{\eqref{#1},\eqref{#2}}{#3}}
\usepackage{color}
\definecolor{verylightblue}{rgb}{0.95, 0.95, 0.95}  %{0.9 0.95 1}
\definecolor{lightblue}{rgb}{0.7, 0.7, 1}

\definecolor{eqyellow}{rgb}{0.9375,0.8984,0.5469}
\definecolor{subeqyellow}{rgb}{1,0.9373,0.8353}

\definecolor{darkcyan}{rgb}{0.0, 0.45, 0.95} % modified from {0.0, 0.55, 0.55}

\definecolor{mygreen}{rgb}{0.3, 0.6, 0.3} %{0.9 1 0.9}
\definecolor{verylightgreen}{rgb}{0.95, 0.95, 0.95} %{0.9 1 0.9}
\definecolor{verydarkgreen}{rgb}{0, 0.5, 0}
\definecolor{darkgreen}{rgb}{0.85, 0.85, 0.85}  %{0 0.5 0}
\definecolor{mydarkgreen}{rgb}{0, 0.5, 0} %{0.9 1 0.9}

\definecolor{mybrown}{rgb}{0.85, 0.4, 0.3}
\definecolor{verylightbrown}{rgb}{0.98, 0.72, 0.58}
\definecolor{verydarkbrown}{rgb}{0.44, 0.26, 0.26}

\definecolor{orange}{rgb}{1, 0.5, 0}

\definecolor{BurntOrange}{rgb}{1,0.356,0}

\definecolor{mydarkred}{rgb}{1,0.086,0.255}

\definecolor{RoseVYDP}{rgb}{0.84,0.086,0.255}

\definecolor{dgreen}{rgb}{0, 0.8, 0.5}     

\definecolor{CanaryBRT}{rgb}{1,0.76,0.26}

\definecolor{cyan}{rgb}{0, 1, 1}
\definecolor{verylightgray}{rgb}{0.95, 0.95, 0.95}
\definecolor{lightgray}{rgb}{0.8, 0.8, 0.8}
\definecolor{verylightred}{rgb}{1, 0.8, 0.78}
\definecolor{verylightyellow}{rgb}{0.99, 0.98, 0.5}

\newcommand{\ignore}[1]{{}}

\ifdefined\TC\else\newenvironment{TC}{\left\{\begin{array}{ll}}{\end{array}\right.}\fi

\numberwithin{equation}{section}

\makeatletter
\newif\iftoc@numbered
\def\toc@test#1#2#3{\ifx\relax#2\relax\global\toc@numberedfalse\fi}
\def\@tocline#1#2#3#4#5#6#7{\relax
  \ifnum #1>\c@tocdepth \else
  \global\toc@numberedtrue
  \setbox\z@\hbox{\let\tocsection\toc@test\let\tocsubsection\toc@test
    \let\hyper@linkstart\@gobbletwo\let\hyper@linkend\relax #6}%
  \ifnum#1=1 \global\toc@numberedtrue\fi
  \iftoc@numbered\expandafter\@firstoftwo\else\expandafter\@secondoftwo\fi{%
    \par \addpenalty\@secpenalty\addvspace{#2}%
    \begingroup \hyphenpenalty\@M
    \@ifempty{#4}{\@tempdima\csname r@tocindent\number#1\endcsname\relax}%
                 {\@tempdima#4\relax}%
    \parindent\z@ \leftskip#3\relax \advance\leftskip\@tempdima\relax
    \rightskip\@pnumwidth plus4em \parfillskip-\@pnumwidth
    #5\leavevmode\hskip-\@tempdima #6\nobreak\relax
    \ifnum#1=1\hfill\else\dotfill\fi\hbox to\@pnumwidth{\hfil\@tocpagenum{#7}}\par
    \nobreak
    \endgroup}{}%
  \fi}
\def\l@section{\@tocline{1}{1ex}{0pt}{2.3em}{\bfseries}}
\def\l@subsection{\@tocline{2}{0pt}{0pt}{2.3em}{}}
\renewcommand{\tocsection}[3]{%
  \@ifnotempty{#2}{\makebox[2.3em][l]{#2.}}#3}
\renewcommand{\tocsubsection}[3]{%
  \@ifnotempty{#2}{\makebox[3em][l]{#2}}#3}
\makeatother

\makeatletter
\newcommand{\cbsq}{\mathord{\mathpalette\cbsq@{}}}
\def\cbsq@#1#2{\vcenter{\hbox{\scalebox{0.5}{$\m@th#1\blacksquare$}}}}
\makeatother
\newcommand{\Usq}{U_{\cbsq}}
\newcommand{\esq}{e_{\cbsq}}
\newcommand{\subfig}[2]{\begin{tabular}[b]{@{}c@{}}#1\\[1pt]\small(#2)\end{tabular}}
\newcommand{\closinghead}[1]{\par\bigskip\begin{center}{\normalfont\scshape #1}\end{center}\nopagebreak}
\newcommand{\Msq}{M_{\cbsq}}
\newcommand{\Fsq}{F_{\cbsq}}
\newcommand{\T}{\mathbb{T}}
\newcommand{\eh}{\widehat{j_\theta}}

\title[Square-lattice crystallization of two-component Coulomb systems]{Square-lattice crystallization of two-component Coulomb systems with hard cores}
\author{H.~Kn\"upfer, T.~Laux}
\address{Institute for Mathematics and Interdisciplinary Center for Scientific Computing\\
         Heidelberg University\\
         Im Neuenheimer Feld 205\\
         D-69120 Heidelberg\\
         Germany}
\email{knuepfer@uni-heidelberg.de, tim.laux@math.uni-heidelberg.de}

\begin{document}

\begin{abstract}
  We consider $2N$ point charges $\pm1$ in the plane and on a flat torus,
  interacting through the two-dimensional Coulomb kernel or the
  three-dimensional Coulomb kernel restricted to the plane, with hard cores. For
  hard cores of equal diameter $1$ and both kernels we show that on every torus
  the energy per pair of ions is at least that of the alternating square lattice
  (the two-dimensional rock-salt structure, or checkerboard), for all neutral
  configurations whose periodic lift is $1$-separated, with equality only for
  the checkerboard on tori that carry it. The proofs combine a duality principle
  for the Coulomb energy, a new family of \emph{screening cells} (balls cut only
  by the bisectors with oppositely charged ions), a planarity argument for the
  graph of short opposite bonds, a ray transplant of the checkerboard potential,
  and two monotonicity statements for the checkerboard potential along rays,
  which we prove by the maximum principle. Unlike the related results for one
  species, the proof is not computer-assisted. We also show that every missing
  bond costs a fixed amount of energy, and that the minimal energy of $2N$ ions
  in the plane exceeds $N$ times the checkerboard energy per pair of ions by an
  amount of order $\sqrt N$.

\smallskip
\noindent
{\bf Mathematics Subject Classification (MSC2020):}
49S05 (primary); %Variational principles of physics (should also be assigned at least one other classi cation number in Section 49)
49N15; %Duality theory (optimization)
82D25; %statistical mechanics of crystals
82B21 (secondary). % Lattice systems (Ising, dimer, Potts, etc.) and systems on graphs arising in equilibrium statistical mechanics 

\noindent
{\bf Keywords:}
Crystallization, interacting particles, Coulomb interaction, hard core, duality, calibration.

\smallskip

\end{abstract}

\maketitle

\setcounter{tocdepth}{2}

%Per Hand den toc nach oben geschoben, damit der Seitenumbruch vor den Referenzen verhindert wird
\vspace{-5pt}

\tableofcontents

\section{Introduction}\label{sec:intro}

\subsection{Motivation and problem}\label{subsec:problem}
Why do interacting particles arrange themselves periodically? This crystallization problem is open in general; rigorous results exist mainly for one species of particles, for short-range interactions, or for comparisons among lattices only~\cite{BL}. Ionic crystals such as rock salt are the textbook example of crystalline order, and they add two difficulties. There are two species of opposite charge, so the ground state results from a balance between the attraction of opposite charges, the repulsion of like charges and a short-range repulsion that prevents collapse. And the ions interact through the long-range Coulomb potential, whose sums over a crystal do not converge absolutely. In this paper we study the simplest two-dimensional model of an ionic crystal and prove, for the two natural interaction kernels, that its ground state is the alternating square lattice, the two-dimensional analog of rock salt.

\medskip
We study the energy
\begin{align}
  \EE_{\R^2}(X):=\frac12\sum_{i\ne j}q_iq_j\,g(x_i-x_j)\label{eq:ER2}
\end{align}
of $2N$ ions at positions $X=\{x_1,\dots,x_{2N}\}\subset\R^2$ with charges $q_i\in\{\pm1\}$. The ions interact through the Coulomb kernel in two dimensions (\emph{log-gas model}) or through the physical Coulomb interaction of charges confined to a plane (\emph{Coulomb model}):
\begin{align}
  g(x)=\log\frac1{|x|}\quad\text{(log-gas model)},\qquad\qquad
  g(x)=\frac1{|x|}\quad\text{(Coulomb model)} .\label{eq:kernels}
\end{align}
Real ions are not point charges: their electron shells repel each other strongly at short distances. We model this short-range repulsion by hard cores of diameter $1$:
\begin{align}
  |y-y'|\ge1\qquad\text{for all distinct ions }y,y'.\label{eq:H}
\end{align}
Without it the energy would be unbounded below, since opposite charges attract. By the scaling law \eqref{eq:scalingab}, the diameter $1$ is no restriction.

\medskip
The energy is extensive, so one expects its minimum to be $Ne+o(N)$, where $e$ is the energy per pair of ions of the optimal infinite crystal. To find $e$ we remove the boundary of the cluster and consider periodic configurations: $2N$ ions in a period cell of a lattice $\Lambda\subset\R^2$, that is, on the flat torus $\T=\R^2/\Lambda$. Each ion now interacts with all other ions and with all their periodic images, and also with its own images. Since the sum of $g$ over the periodic images does not converge absolutely, we replace it by the Green function $G$ of the torus, the potential of a unit charge together with its periodic images and a uniform background of opposite charge. The energy per period of ions at $X=\{x_1,\dots,x_{2N}\}\subset\T$ with charges $q=(q_1,\dots,q_{2N})$ is
\begin{align}
  \EE(X,q):=\frac12\sum_{i\ne j}q_iq_jG(x_i-x_j)+NG^{\mathrm{reg}} ,\label{eq:energy}
\end{align}
where the constant $G^{\mathrm{reg}}$ accounts for the interaction of each ion with its own periodic images; $G$ and $G^{\mathrm{reg}}$ are defined in Section~\ref{subsec:periodic}. This energy is consistent with \eqref{eq:ER2}: a finite cluster placed on a large torus has the energy $\EE_{\R^2}(X)+o(1)$ (Lemma~\ref{lem:thermo}). On the torus we consider neutral configurations,
\begin{align}
  q_i\in\{\pm1\},\qquad \sum_{i=1}^{2N}q_i=0 ,\label{eq:neutral}
\end{align}
and impose the hard core \eqref{eq:H} on $X$ together with all its periodic images. We call such a pair $(X,q)$ a \emph{charged configuration} and write $\EE(X)$ when the charges are clear.

\begin{figure}[t]
\centering
\includegraphics{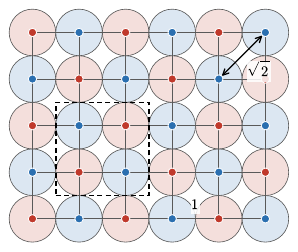}
\caption{The checkerboard: each ion touches four ions of opposite charge; the dashed square is a period cell of a torus on which it is periodic.}\label{fig:checkerboard}
\end{figure}

\medskip
The natural candidate for the ground state is the \emph{checkerboard} $\CC$ (Fig.~\ref{fig:checkerboard}), the square lattice $\Z^2$ with the charge $(-1)^{m+n}$ at $(m,n)$, the two-dimensional analog of the rock-salt structure. Every ion touches four ions of the opposite charge, and like ions are at distance $\sqrt2$. The question, raised for lattices in~\cite{BK,BFK}, is whether the checkerboard minimizes the energy among \emph{all} configurations.

\subsection{Main results}
Our main result answers this question in both models: on every torus, every neutral configuration with the hard core has at least the energy of the checkerboard, and equality holds only for the checkerboard itself.

\begin{theorem}[Optimality of the checkerboard]\label{thm:main}
  Let $\Lambda\subset\R^2$ be a lattice and let $(X,q)$ be a charged configuration on $\R^2/\Lambda$, $X=\{x_1,\dots,x_{2N}\}$, satisfying \eqref{eq:neutral} and \eqref{eq:H}. Then, in both models,
  \begin{align}
    \EE(X,q)\ge N\esq ,\label{eq:thmmain}
  \end{align}
  with equality if and only if $(X,q)$ is a rotated and translated checkerboard; this requires that the checkerboard is $\Lambda$-periodic together with its charges (Lemma~\ref{lem:compatible}). Here $\esq$ is the energy of the checkerboard per pair of ions,
    \begin{align}
      \esq=\begin{TC}
        \log\dfrac{\sqrt2}{\varpi}=-0.617\ldots & \text{in the log-gas model},\\[4pt]
        -\Msq=-1.615\ldots & \text{in the Coulomb model},
      \end{TC}\label{eq:thmA}
    \end{align}
    where $\varpi$ is the lemniscate constant and $\Msq$ is the checkerboard's Madelung
    constant.
\end{theorem}

\medskip
Theorem~\ref{thm:main} is a global statement: the checkerboard minimizes the energy among all configurations with the hard core, not only among lattices or near the checkerboard, and the same holds for both kernels. The equality case shows that the minimizer is unique up to symmetries whenever the checkerboard fits on the torus. The proof does not use a computer; only the numerical values of constants such as $\Msq$ are computed, in interval arithmetic (Appendix~\ref{app:constants}).

\medskip
The periodic problem also determines the energy of finite clusters in the plane. We call two opposite ions at distance less than $\sqrt2$ \emph{bonded} and write $\Gamma$ for the graph of bonds and $|\Gamma|$ for the number of bonds, per period on a torus (Definition~\ref{def:opp}). In the checkerboard every ion has four bonds, and in general $|\Gamma|\le4N$ (Lemma~\ref{lem:planar}).

\begin{theorem}[Finite clusters in the plane]\label{cor:large}
In both models, let $X$ be a finite configuration of $2N$ charges in $\R^2$ satisfying \eqref{eq:neutral} and \eqref{eq:H}. Let $\Gamma$ be its bond graph, $c$ the number of connected components of $\Gamma$, isolated ions included, and $p$ the number of edges of the boundary walk of the unbounded face of $\Gamma$.
\begin{enumerate}
\item\label{cor:large:i} Every missing bond costs at least $2\Fsq$, and
\begin{align}
\EE_{\R^2}(X)-N\esq\ \ge\ 2\Fsq\,(4N-|\Gamma|)\ \ge\ \Fsq\,(4c+p)\ \ge\ \Fsq\sqrt N .\label{eq:largei}
\end{align}
\item\label{cor:large:ii} There is a constant $C$, independent of $N$, such that
\begin{align}
\Fsq\sqrt N\le\inf_X\EE_{\R^2}(X)-N\esq\le C\sqrt N,\label{eq:large}
\end{align}
where the infimum is taken over all such configurations $X$.
\end{enumerate}
Here $\Fsq:=F(\frac12)>0$ is the face cost of the square, with $F$ as in \eqref{eq:F}.
\end{theorem}

\medskip
By \ref{cor:large:ii}, the energy per pair of ions of the best large cluster is that of the periodic checkerboard, and the excess is a boundary effect of order $\sqrt N$, the number of ions at the boundary. By \ref{cor:large:i}, every finite cluster has energy larger than $N\esq$, and a near-minimizer, with $\EE_{\R^2}(X)-N\esq\le C\sqrt N$, has $O(\sqrt N)$ connected components and an outer boundary of $O(\sqrt N)$ edges: it cannot split into many pieces or be long and thin.

\medskip
The same bound holds on every torus: in the setting of Theorem~\ref{thm:main}, $2\Fsq(4N-|\Gamma|)\le\EE(X)-N\esq$ for the bonds per period (Proposition~\ref{prop:bound}), so every missing bond costs at least $2\Fsq$. Part~\ref{cor:large:i} follows from this periodic bound and an Euler count for the bond graph (Lemma~\ref{lem:missing}); the upper bound in \ref{cor:large:ii} comes from a square patch of the checkerboard (Appendix~\ref{app:large}). The proof of Theorem~\ref{thm:main} also pays for stretched bonds and for overlaps of like cells (Proposition~\ref{prop:bound}). The numerical values of $\Fsq$ are given in Appendix~\ref{app:constants}.

\subsection{Structure and idea of the proof}\label{subsec:idea}
\begin{figure}[t]
\centering
\subfig{\includegraphics{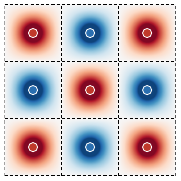}}{a}\hspace{1.5em}
\subfig{\includegraphics{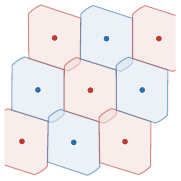}}{b}\hspace{1.5em}
\subfig{\includegraphics[scale=1.9,trim=5.4pt 13.7pt 9.7pt 12.2pt,clip]{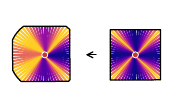}}{c}
\caption{Idea of the proof. (a) The checkerboard potential is zero on the cell edges (dashed). (b) Screening cells in a perturbed configuration. (c) Ray transplant from the square (right) to a cell (left); the rays are colored by their length.}\label{fig:idea}
\end{figure}
The proof is a calibration argument. By a calibration we mean a lower bound for the energy that is assembled from local pieces and is sharp on the expected minimizer, so that the minimizer itself provides the matching upper bound. Lower bounds of this kind are a classical tool in the calculus of variations, and in crystallization problems they appear, for instance, as the linear programming bounds behind the optimality results for lattices and point configurations~\cite{CK,CKMRV} and as local counting arguments for short-range interactions~\cite{HR,FK20}. For the long-range Coulomb interaction the difficulty is that the energy cannot be split directly into local contributions. Muratov and Simon~\cite{MS} recently overcame this difficulty for one species of particles with a neutralizing background in the plane: they built a calibration from the electrostatic duality principle, from Voronoi cells, from a transplant of the potential of the triangular lattice along rays and from an Euler identity for the Voronoi tessellation, and proved Wigner crystallization with computer assistance. We follow the same overall strategy. Two species of opposite charge without background, however, need different cells and a different global step. We first describe the structure of the checkerboard that makes this possible, then the duality principle, and finally the three steps of the proof.

\medskip

\paragraph{Structure of the checkerboard.} The checkerboard comes with a natural tessellation of the plane into the unit squares $x_i+Q$ centered at the ions, $Q=(-\frac12,\frac12)^2$ (Fig.~\ref{fig:idea}a). The potential $\Usq$ vanishes on the edges of these squares: the reflection in an edge maps the checkerboard to itself and reverses all charges, so by the mirror charge principle of electrostatics the potential vanishes on the mirror (Lemma~\ref{lem:nodal}). Each ion is thus shielded from all other ions by the boundary of its square, as if the square were a grounded conductor: in this sense its neighbors screen it completely. The energy per ion is therefore the energy $\EE_Q(0)$ of a single charge in a grounded square, and $\esq=2\EE_Q(0)$ (Corollary~\ref{cor:dirichletcell}). The proof compares the cells of an arbitrary configuration with the square.

\medskip
\paragraph{Duality} The energy is the field energy of the potential $U$, renormalized at the ions; in the Coulomb model $U$ is the potential in three-dimensional space of the charges in the plane. For every test potential $V$ with the same singularities at the ions (Lemma~\ref{lem:duality}),
\begin{align*}
\EE(X)=\II(V)+\frac1{2\sig_{n-1}}\int|\nabla(U-V)|^2\ \ge\ \II(V),\qquad\II(V):=\sum_iq_iV_i^{\mathrm{reg}}(x_i)-\FF(V).
\end{align*}
Here $\II(V)$ is the energy written in dual form: the work of the charges in the regular part of $V$ minus the field energy $\FF(V)$ of $V$. For $V=U$ the work is $2\EE(X)$ and the field energy is $\EE(X)$, so $\II(U)=\EE(X)$; for any other $V$ the defect is the field energy of the difference. So every test potential gives a lower bound. We use this twice: on the torus, and in single cells with zero boundary values, where the energy of a charge at $x$ in a grounded cell $D$ is denoted by $\EE_D(x)$.

\medskip
\paragraph{Step 1: A global test potential.} On the checkerboard each ion is screened by the bisectors with its opposite neighbors. We imitate this in an arbitrary configuration (Fig.~\ref{fig:idea}b): around each ion $x_i$ we take the disc of radius $\frac1{\sqrt2}$, the circumradius of $Q$, and cut it only by the bisectors with its $n_i$ \emph{close opposite neighbors}, the oppositely charged ions at distance less than $\sqrt2$. The global test potential is $V=\sum_iq_i\psi_{D_i}$, where $\psi_{D_i}$ is the Green function of this \emph{screening cell} $D_i$. Cells of opposite ions are disjoint, and overlapping cells of like ions only increase the bound, since $\psi_{D_i}$ is harmonic in $D_i$. This gives
\begin{align}
\EE(X)\ge\sum_{i=1}^{2N}\EE_{D_i}(x_i)\label{eq:idea1}
\end{align}
(Theorem~\ref{thm:oppcell}), with equality on the checkerboard. Partitions into disjoint cells give bounds of the same form, but they are too weak (Section~\ref{subsec:partition}).

\medskip
\paragraph{Step 2: Planarity.} Two segments of length less than $\sqrt2$ between points at mutual distance at least $1$ cannot cross: otherwise their endpoints form a convex quadrilateral with sides at least $1$, one of its angles is at least $\frac\pi2$, and the opposite diagonal has length at least $\sqrt2$. Hence the opposite pairs at distance less than $\sqrt2$ form a planar graph, which is bipartite since it joins opposite charges. Euler's formula for planar bipartite graphs, applied on large periodic patches, gives at most $4N$ such bonds per period, that is,
\begin{align}
\sum_{i=1}^{2N}(n_i-4)\le0\label{eq:idea3}
\end{align}
(Lemma~\ref{lem:planar}). In words, on average an ion has at most four close opposite neighbors.

\medskip
\paragraph{Step 3: A local test potential and the cell inequality.} The cell energies enter \eqref{eq:idea1} exactly, so each can be bounded separately, by a second application of duality in the single cell $D_i$ with zero boundary values. Here we use an explicit test potential, the ray transplant $\varphi_{D_i}$ (Fig.~\ref{fig:idea}c). Along the ray from $x_i$ in direction $\omega$, which leaves $D_i$ at distance $\tau(\omega)\in[\frac12,\frac1{\sqrt2}]$, $\varphi_{D_i}$ has the profile of $\Usq$ along the ray in the square that leaves $Q$ at the same distance. By Lemma~\ref{lem:nodal} it vanishes on $\partial D_i$. Its dual functional is an integral over directions of explicit one-dimensional ray densities of $\Usq$ (Proposition~\ref{prop:cellformula}). Arcs of the circle of radius $\frac1{\sqrt2}$ give a constant contribution $\beta$ per unit angle, and each face of $D_i$, cut by an opposite neighbor $x_k$, changes this by $-F(\frac12|x_k-x_i|)$, where $F$ is decreasing. Since $F(\delta)\le\Fsq$ for all faces, where $\Fsq:=F(\frac12)>0$ is the cost of a face of the square, this gives the cell inequality
\begin{align}
\EE_{D_i}(x_i)\ge\tfrac12\esq-\Fsq(n_i-4)\label{eq:idea2}
\end{align}
(Proposition~\ref{prop:cell}). Using $\varphi_{D_i}$ directly in the global test potential of Step~1 would give the same diagonal terms, but cross terms without sign, since the transplant is not harmonic; the two applications of duality separate the global problem from the local one.

The cell inequality needs two inequalities for the ray densities (Proposition~\ref{prop:reduction}), which follow from their monotonicity (Theorem~\ref{thm:V}). The derivatives of the ray densities are integrals along the rays of $\Psi\,\partial_1\Psi$ and $\Psi\,\partial_2\Psi$, where $\Psi$ is the angular derivative of $\Usq$ divided by the distance from the axis of the ray $\theta=0$ (Lemma~\ref{lem:Vrep}). In the triangle between this axis and the diagonal, $\Psi$ is positive, increasing in $x_1$ and decreasing in $x_2$ (Lemma~\ref{lem:Vsign}, Fig.~\ref{fig:transplant}c). All three signs follow from the maximum principle: Lemma~\ref{lem:nodal} gives the signs on the edge of the square, and $\Psi$, viewed as a function of $x_1$, $|\xi|$ with $\xi\in\R^3$ (and $x_3$), is harmonic. This also gives $\Fsq>0$.

\medskip
\paragraph{Conclusion} Combining the three inequalities,
\begin{align*}
\EE(X)\upref{eq:idea1}{\ge}\sum_i\EE_{D_i}(x_i)\upref{eq:idea2}{\ge}N\esq-\Fsq\sum_i(n_i-4)\upref{eq:idea3}{\ge}N\esq .
\end{align*}
The cell inequality alone does not suffice, since it rewards crowding: a cell with more than four opposite neighbors has a bound below $\frac12\esq$, and six neighbors at distance $1$ around an ion are compatible with the hard core. Planarity pays for these gains by the cells with fewer neighbors. All three inequalities are equalities on the checkerboard. Conversely, in the case of equality every ion has exactly four close opposite neighbors, at distance $1$ and in orthogonal directions, and the configuration is a checkerboard.

\subsection{Relation to the literature}
We compare our results with earlier work on lattice sums and ionic crystals, on crystallization for short-range interactions, and on Coulomb systems, and then with the method of Muratov and Simon.

\paragraph{Lattice sums and ionic crystals} The electrostatic energy of an ionic crystal is a conditionally convergent lattice sum. Madelung~\cite{Mad} computed it for rock salt, and Ewald~\cite{Ewa} introduced the splitting into rapidly convergent sums that underlies the Green function of the torus used here. Born~\cite{Born} conjectured that the alternating distribution of charges is optimal on a cubic lattice. Bétermin and Knüpfer~\cite{BK} proved Born's conjecture
on the optimal distribution of charges on a fixed orthorhombic
lattice. Bétermin, Faulhuber and Knüpfer~\cite{BFK} studied the rock-salt
structure among lattices with periodic charge distributions. Luo, Ren and
Wei~\cite{LRW} obtained non-hexagonal, in particular square, optimal lattices
for a two-species interacting system. These results compare lattices only. For
one species, see the review~\cite{BL}, Montgomery's theorem on theta functions~\cite{Mon}, the linear programming method and
universal optimality~\cite{CK,CKMRV}, and its consequences for Coulomb and Riesz
lattices~\cite{PS20}.

\paragraph{Crystallization for short-range interactions} Among all
configurations, crystallization was first proved for one species with
short-range interactions in two dimensions: for sticky discs by Heitmann and
Radin~\cite{HR}, building on Harborth's bound for the number of
contacts~\cite{Har}, for soft discs by Radin~\cite{Rad}, and for a class of
Lennard-Jones-type potentials by Theil~\cite{The}; see also~\cite{GR} for the
infinite-volume problem. For finite clusters, the ground states converge to a
Wulff shape~\cite{AYFS}, and their deviation from it is of order
$N^{3/4}$~\cite{Sch,DPS,MPSS}. Square-lattice crystallization of finite
clusters, with a square Wulff shape, was proved by Mainini, Piovano and
Stefanelli~\cite{MPS} for two- and three-body interactions, and by Bétermin, De
Luca and Petrache~\cite{BDP} for a class of two-body potentials. For two
species, Friedrich and Kreutz proved crystallization for ionic dimers on the
hexagonal lattice~\cite{FK19} and finite crystallization with Wulff shapes for
ionic compounds in the square lattice~\cite{FK20}, for short-range
interactions. Kreutz and Ziereis~\cite{KZ} study a charge-dependent hard-sphere
model, and Bétermin, Knüpfer and Nolte~\cite{BKN} treat alternating
two-component systems in one dimension.  In the sticky limit, where only
contacts count~\cite{HR,HC17}, the square grid can be deformed at fixed bond
lengths without changing the energy, so that the ground states are degenerate
(floppy); such lattices are observed for colloids in which only unlike particles
bind~\cite{HSN18,MHK24}. The long-range interaction removes this
degeneracy. Theorem~\ref{cor:large} is the long-range analog of the surface
scaling in~\cite{AYFS,MPS,FK20}: the excess energy of large clusters is of order
$\sqrt N$; we do not determine the shape of minimizers.

\paragraph{Coulomb systems} Lieb and Lebowitz~\cite{LL} proved the existence of the thermodynamic limit for Coulomb systems of positive and negative charges; for neutral systems the limit does not depend on the shape of the domain. Onsager's lemma~\cite{Ons} gives the classical lower bound per particle; our partition bound \eqref{eq:partition} is a sharpened grounded-conductor version. For one species with a neutralizing background, the next-order energy of Coulomb and Riesz gases is described by renormalized energies~\cite{SS15,PS17}; see the review~\cite{Lew} for what is known about their minimizers. In electrolytes, the Debye--Hückel theory~\cite{DH} describes screening at positive temperature. Assoud, Messina and Löwen~\cite{AML} computed the phase diagram of binary charged hard discs in the Coulomb model numerically.

\paragraph{The method of Muratov and Simon} Muratov and Simon~\cite{MS} proved, computer-assisted,
that the triangular lattice is optimal for the one-component plasma (jellium) in
the plane. In a companion note~\cite{MS2} they announce a computer-assisted
proof that triangular lattices uniquely minimize the two-dimensional
\emph{logarithmic} Coulomb energy of one species of particles with a uniform
neutralizing background in compatible periodic boxes (rigidity of the
Abrikosov lattice), which implies that the triangular lattice minimizes the
renormalized energy of Sandier and Serfaty~\cite{SS15}. The calibration combines
signed right triangles attached to the Voronoi cells, a null-Lagrangian identity
for the vertex degrees of the Voronoi tessellation and a ray-transplanted
comparison potential as in~\cite{MS}. Muratov and Novaga~\cite{MN} treat the BCC lattice in three
dimensions, among lattices.

\medskip

Theorem~\ref{thm:main} in the log-gas model has the same kernel as~\cite{MS2},
and in the Coulomb model the three-dimensional Coulomb kernel. In both models there are two species of opposite charge, no background, and a hard
core, which is needed since otherwise opposite charges collapse. The optimal
structure is the alternating square lattice instead of the triangular one. Our
calibration is of a different kind. It is built from the nodal structure of the
checkerboard potential, which vanishes on all edges of the square cells, so that
cell energies are expressed by Dirichlet Green functions, and it uses screening
cells, cut only by the bisectors with ions of the opposite charge, rather than
Voronoi cells. The global combinatorial step is in both cases an Euler count
with a negative coefficient. In~\cite{MS,MS2} it is applied to the Voronoi
tessellation of all particles and is sharp exactly when all Voronoi vertices
have degree three, which is the case for the triangular lattice but not for the
square lattice. We apply it to the planar bipartite graph of short opposite
bonds, for which the checkerboard is extremal
(Lemma~\ref{lem:planar}). In~\cite{MS,MS2} the inequalities for functions of
one variable along rays are verified in interval arithmetic. Here the
corresponding monotonicity statements (Theorem~\ref{thm:V}) are proved by the maximum principle
(Section~\ref{sec:V}), and the computer is used only for the numerical values of
the constants. To our knowledge Theorem~\ref{thm:main} is the first optimality
result for a two-component Coulomb system among all configurations in two dimensions; in one dimension, alternating chains were treated in~\cite{BKN}.

\medskip

\paragraph{Organization}
Section~\ref{sec:setting} introduces a notation in which both models are treated at once, defines potentials, Green functions and the energy, proves the nodal structure of the checkerboard, and contains the duality lemma; from there on, statements without a reference to a model hold in both models. Section~\ref{sec:proof} proves Theorem~\ref{thm:main}: screening cells, the global bound and the planarity lemma (Steps~1 and~2, Section~\ref{subsec:partition}), the ray transplant and the cell inequality (Step~3, Section~\ref{sec:ray}), the monotonicity of the ray densities by the maximum principle (Section~\ref{sec:V}), and the conclusion together with the lower bounds of Theorem~\ref{cor:large} (Section~\ref{sec:proofs}). The appendix contains the potential theory of the Green functions, including the arguments that are specific to the Coulomb model (Appendix~\ref{app:green}), two computations along rays (Appendix~\ref{app:rayC}), the upper bound of Theorem~\ref{cor:large} (Appendix~\ref{app:large}), and the numerical values of the constants (Appendix~\ref{app:constants}).

\section{Preliminaries}\label{sec:setting}

In this section we explain the geometry of the two models, define potentials, Green functions and the periodic energy, study the checkerboard and its nodal structure, and prove the duality lemma, the basic tool of the proof. Throughout, $\Lambda\subset\R^2$ is a lattice, $\T=\R^2/\Lambda$, $|\T|$ is its area, and $\Lambda^*=\{k\in\R^2:k\cdot\lambda\in2\pi\Z\text{ for all }\lambda\in\Lambda\}$ is the dual lattice. The torus is fixed; the subscript $\Lambda$, as in $\EE_\Lambda$ or $G_\Lambda$, is written only where the torus changes.

\subsection{Two- and three-dimensional potentials}\label{subsec:models}
The charges always lie in a plane, but the potential they generate lives in a space of dimension $n \in \{2,3\}$. In the log-gas model $g(x)=\log\frac1{|x|}$ is the fundamental solution of $-\Delta$ in $\R^2$, so the potential is a function in the plane, or on the torus $\T$. In the Coulomb model $g(x)=\frac1{|x|}$ is the restriction to the plane of the fundamental solution of $-\Delta$ in $\R^3$. The potential of charges in the plane $\R^2\times\{0\}$ is then a harmonic function in $\R^3$ away from the charges, and it is even in the vertical variable $x_3$. Accordingly it lives on $\hat\T=\T\times\R$, and the charges sit on $\T\times\{0\}$, which we identify with $\T$.

\medskip
To treat both models at once we write $n=2,3$ for the dimension of the potential space and $\hat A$, $\hat x$ for the sets and points in which potentials live (Table~\ref{tab:models}). In particular, for a cell $D\subset\R^2$ the set $\hat D$ is $D$ itself or the vertical column $D\times\R$. A point $x$ of the plane or of the torus corresponds to $\hat x=x$ if $n=2$ and to $\hat x=(x,0)$ if $n=3$. We identify $x$ with $\hat x$: balls $B_\varepsilon(x)$ are balls in $\R^n$ about $\hat x$, gradients and Dirichlet integrals are taken in $\R^n$, and surface integrals are taken with respect to $\mathcal H^{n-1}$.
\begin{table}[ht]
\centering\small
\begin{tabular}{@{}lll@{}}
\toprule
 & log-gas model & Coulomb model\\
\midrule
dimension of the potential space & $n=2$ & $n=3$\\
kernel on $\R^n$ & $g(Y)=\log\frac1{|Y|}$ & $g(Y)=|Y|^{-1}$\\
area of the unit sphere, $-\Delta g=\sig_{n-1}\delta_0$ on $\R^n$ & $\sig_1=|S^1|=2\pi$ & $\sig_2=|S^2|=4\pi$\\
renormalization & $m_\varepsilon=\log\frac1\varepsilon$ & $m_\varepsilon=\frac1\varepsilon$\\
potential domain of $A\subset\R^2$ or $A\subset\T$ & $\hat A=A$ & $\hat A=A\times\R$\\
a point $x\in A$ in $\hat A$ & $\hat x=x$ & $\hat x=(x,0)$\\
\bottomrule
\end{tabular}
\caption{Notation for the two models.}\label{tab:models}
\end{table}

\medskip
Both kernels are normalized by $-\Delta g=\sig_{n-1}\delta_0$ on $\R^n$, where $\sig_{n-1}=|S^{n-1}|$ is the area of the unit sphere ($\sig_1=2\pi$, $\sig_2=4\pi$). The \emph{renormalization} $m_\varepsilon$ is the value of the kernel at distance $\varepsilon$, $m_\varepsilon:=g(\varepsilon)$, that is $m_\varepsilon=\log\frac1\varepsilon$ if $n=2$ and $m_\varepsilon=\frac1\varepsilon$ if $n=3$. It is the divergent part of the Dirichlet energy of a unit charge and satisfies
\begin{align}
\frac1{\sig_{n-1}}\int_{B_1(0)\setminus B_\varepsilon(0)}|\nabla g|^2=m_\varepsilon-m_1,\qquad\frac1{\sig_{n-1}}\int_{\partial B_\varepsilon(0)}|\partial_\rho g|\,d\mathcal H^{n-1}=1 ,\label{eq:renorm}
\end{align}
where $\rho$ is the distance to $0$.

\paragraph{Conventions and standing assumptions}
Statements without a reference to a model hold in both models. Where definitions or proofs differ, we treat the models in separate paragraphs; the arguments specific to the unbounded sets $\hat\T$ and $\hat\Ome$ of the Coulomb model are collected in Appendix~\ref{app:green}. Where constants of the two models appear together, they carry the index $n$, e.g.\ $\beta_2$ and $\beta_3$; elsewhere we omit it. Throughout, $\Ome\CUS\R^2$ denotes a domain (open and connected) with compact closure; in particular $\Ome$ is bounded. From now on until the end of Section~\ref{sec:proof} we assume \eqref{eq:H} and, by Lemma~\ref{lem:setting}\,\ref{lem:setting:rep}, that all nonzero periods of $\Lambda$ have length at least $3$. We write
\begin{align}
  Q:= \Big(-\frac12,\frac12 \Big)^2,\qquad R:=\frac1{\sqrt2}\label{eq:QR}
\end{align}
for the unit square cell and its circumradius, the radius of the smallest disc containing $Q$.

\subsection{Potentials, Green functions and energy}\label{subsec:periodic}

For a charged configuration $(X,q)$ on $\T$ we write $\tilde X\subset\R^2$
  for the preimage of $X$ under the projection $\R^2\to\T$, its \emph{periodic
    lift}, with the charges extended periodically. The lattice $\Lambda$ acts on
  $\tilde X$ by translations, and $\tilde X/\Lambda$ is in bijection with
  $X$. Indices refer to points of $\tilde X$ where this is convenient; a sum
  ``per period'' is a sum over one representative of each $\Lambda$-orbit, that
  is, over the points of $X$. The hard core \eqref{eq:H} is imposed on all
distinct $y,y'\in\tilde X$. The energy \eqref{eq:energy} is defined through the
Green function of the torus. In the Coulomb model it is the trace on $\T$ of the
Green function of $\hat\T$. Potentials are singular at the charges, and we
compare them through their regular parts.

\begin{definition}[Regular part]\label{def:reg}
Let $x$ be a point of $\R^2$ or of $\T$ with charge $q\in\{\pm1\}$, and let $V$ be a function on a punctured neighborhood of $\hat x$. The \emph{regular part} of $V$ at $x$ is
\begin{align}
V^{\mathrm{reg}}:=V-q\,g(\cdot-\hat x).\label{eq:reg}
\end{align}
If $V^{\mathrm{reg}}$ extends continuously to $\hat x$, we write $V^{\mathrm{reg}}(x)$ for its value at $\hat x$. For a charged configuration $(X,q)$ we write $V_i^{\mathrm{reg}}$ for the regular part at $x_i$.
\end{definition}

\begin{definition}[Green function of the torus, potential]\label{def:green}\leavevmode
\begin{enumerate}
\item The Green function $\mathcal G$ of $\hat\T$ is the solution of
\begin{align}
  -\Delta\mathcal G=\sig_{n-1}\Big(\delta_{\hat0}-\frac1{|\T|}\,\mathcal H^2\llcorner\T\Big)\quad\text{in }\mathcal D'(\hat\T)\label{eq:GreenT}
\end{align}
with $\int_\T\mathcal G=0$ if $n=2$, and with $\mathcal G(\cdot,x_3)\to0$ as $|x_3|\to\infty$ if $n=3$. Its trace $G:=\mathcal G|_\T$ is the \emph{Green function of the torus}. We set
\begin{align}
  G^{\mathrm{reg}}:=G^{\mathrm{reg}}(0)=\lim_{x\to0}\big(G(x)-g(x)\big).\label{eq:Greg}
\end{align}
\item The \emph{potential} of a charged configuration $(X,q)$ on $\T$ is
\begin{align}
  U(Y):=\sum_jq_j\,\mathcal G(Y-\hat x_j),\qquad Y\in\hat\T.\label{eq:U}
\end{align}
Its regular part at $x_i$ has the value
\begin{align}
  U_i^{\mathrm{reg}}(x_i)=\sum_{j\ne i}q_jG(x_i-x_j)+q_iG^{\mathrm{reg}}.\label{eq:Ureg}
\end{align}
\end{enumerate}
\end{definition}

\medskip
The Green function $G$ is the periodic version of the kernel $g$. Formally, $G(x)=\sum_{\lambda\in\Lambda}g(x+\lambda)$ up to the background term and an additive constant, but this lattice sum does not converge. The constant density $-\frac1{|\T|}$ in \eqref{eq:GreenT} is a neutralizing background: on the compact torus a single point charge has no Green function, since the total flux through $\T$ vanishes, and with the background the periodization is well defined (Lemma~\ref{lem:fourier}). Near $0$ we have $G=g+G^{\mathrm{reg}}+o(1)$; the meaning of the two terms in \eqref{eq:energy} is explained after that formula.

\medskip
For neutral configurations the background does not contribute. The background terms in \eqref{eq:U} cancel, and $U$ is the solution of
\begin{align*}
-\Delta U=\sig_{n-1}\sum_iq_i\delta_{\hat x_i}\quad\text{in }\mathcal D'(\hat\T)
\end{align*}
with zero mean on $\T$ in the log-gas model and with $U(\cdot,x_3)\to0$ as $|x_3|\to\infty$ in the Coulomb model. On $\T$ it is the planar potential $\sum_jq_jG(\cdot-x_j)$.

\begin{lemma}[Fourier representation]\label{lem:fourier}
In both models
\begin{align}
  G(x)=\frac1{|\T|}\sum_{k\in\Lambda^*\setminus\{0\}}\hat g(k)e^{ik\cdot x},\qquad
  \hat g(k)=\frac{2\pi}{|k|^2}\quad(n=2),\qquad\hat g(k)=\frac{2\pi}{|k|}\quad(n=3),\label{eq:GLambda}
\end{align}
where $\hat g(k)=\int_{\R^2}g(x)e^{-ik\cdot x}\,dx$ is the Fourier transform on $\R^2$ of the kernel $g$ (for $n=3$ of its restriction to $\R^2\times\{0\}$), taken in the sense of distributions for $k\ne0$, and the series is the Fourier series of $G$ on $\T$. Moreover, $G\in C^\infty(\T\setminus\{0\})$, and $G-g$ extends to a function in $C^\infty(B_\delta(0))$ for some $\delta>0$, so that $G^{\mathrm{reg}}$ is well defined.
\end{lemma}
The proof is standard and is given in Appendix~\ref{app:fourier}.

\begin{lemma}[Basic properties]\label{lem:setting}\leavevmode
\begin{enumerate}
  \item\label{lem:setting:scaling} For $\lambda>0$,
  \begin{align}
  \EE_{\lambda\Lambda}(\lambda X)=\begin{TC}\EE_\Lambda(X)+N\log\lambda & \text{in the log-gas model},\\ \lambda^{-1}\EE_\Lambda(X) & \text{in the Coulomb model}.\end{TC}\label{eq:scalingab}
  \end{align}
  \item\label{lem:setting:exist} For fixed $\Lambda$ and $N$, minimizers exist whenever the set of admissible configurations is nonempty.
  \item\label{lem:setting:rep} For $k\in\N$, $(X,q)$ is also a configuration of $2k^2N$ ions on $\R^2/k\Lambda$. It satisfies \eqref{eq:H}, its energy is $\EE_{k\Lambda}(X)=k^2\EE_\Lambda(X)$, and it is a checkerboard if and only if $(X,q)$ is.
  \end{enumerate}
\end{lemma}
\begin{proof}
\textit{(i):} The dual lattice of $\lambda\Lambda$ is $\lambda^{-1}\Lambda^*$ and $|\lambda\T|=\lambda^2|\T|$, and $\hat g$ is homogeneous of degree $-2$ in the log-gas model and $-1$ in the Coulomb model. So \eqref{eq:GLambda} gives $G_{\lambda\Lambda}(\lambda x)=G_\Lambda(x)$ and, with $g(\lambda x)=g(x)-\log\lambda$, $G^{\mathrm{reg}}_{\lambda\Lambda}=G^{\mathrm{reg}}_\Lambda+\log\lambda$ in the log-gas model; in the Coulomb model $G_{\lambda\Lambda}(\lambda x)=\lambda^{-1}G_\Lambda(x)$ and $G^{\mathrm{reg}}_{\lambda\Lambda}=\lambda^{-1}G^{\mathrm{reg}}_\Lambda$. Inserting both into \eqref{eq:energy} and using the neutrality identity
\begin{align}
\sum_{i\ne j}q_iq_j=\Big(\sum_iq_i\Big)^2-\sum_iq_i^2=-2N\label{eq:qq}
\end{align}
gives \eqref{eq:scalingab}.

\medskip
\textit{(ii):} The admissible configurations form a compact subset of $\T^{2N}$ on which all mutual distances are bounded below, so $\EE$ is continuous there.

\medskip
\textit{(iii):} The potential $U$ of $(X,q)$ is $\Lambda$-periodic, hence $k\Lambda$-periodic, and it is the potential of the repeated configuration. By Lemma~\ref{lem:EFU}, the energy is $\frac12\sum_iq_iU_i^{\mathrm{reg}}(x_i)$, now summed over $k^2$ copies of each ion. The hard core and the checkerboard property refer to the periodic lift, which does not change.
\end{proof}

\medskip
Finite clusters in the plane can be placed on large tori. This reduces the lower bound in Theorem~\ref{cor:large} to the periodic setting.

\begin{lemma}[Finite clusters from tori]\label{lem:thermo}
  Let $X\subset\R^2$ be a finite configuration satisfying \eqref{eq:neutral} and \eqref{eq:H}, and let $\Lambda$ be a
  lattice. Then $X$, viewed on $\R^2/L\Lambda$, satisfies \eqref{eq:H} for $L$ large, and
  \begin{align}
    \lim_{L\to\infty}\EE_{L\Lambda}(X)=\EE_{\R^2}(X).\label{eq:thermo}
  \end{align}
\end{lemma}
\begin{proof}
  \eqref{eq:H} holds as soon as the shortest period of $L\Lambda$ exceeds
  $1+\operatorname{diam}X$. By Lemma~\ref{lem:fourier}, $G_\Lambda-g$ is smooth near $0$, and it is even, since $\Lambda=-\Lambda$. So its gradient vanishes at $0$, and
  \begin{align}
    G_\Lambda(x)=g(x)+G^{\mathrm{reg}}_\Lambda+O(|x|^2)\qquad\text{as }x\to0.\label{eq:Gnear0}
  \end{align}
  By the proof of Lemma~\ref{lem:setting}\,\ref{lem:setting:scaling} and \eqref{eq:Gnear0}, applied to $G_\Lambda(x/L)$, we obtain, locally uniformly in $x\ne0$,
  \begin{align*}
    G_{L\Lambda}(x)=g(x)+G^{\mathrm{reg}}_{L\Lambda}+O(|x|^2L^{-2}).
  \end{align*}
  We insert this into \eqref{eq:energy}. The constant $G^{\mathrm{reg}}_{L\Lambda}$ is multiplied by
  $\frac12\sum_{i\ne j}q_iq_j+N$, which is zero by \eqref{eq:qq}. The remaining
  error terms tend to zero as $L\to\infty$, which gives \eqref{eq:thermo}.
\end{proof}

The energy can be expressed through the potential $U$ once the self-interaction of the charges is removed. At $x_i$ the potential $U$ is infinite, because it contains the charge's own potential $q_ig(\cdot-\hat x_i)$; what remains, $U_i^{\mathrm{reg}}$, is the potential that the charge at $x_i$ feels from all other charges, including its own periodic images. So the energy is half the sum of $q_iU_i^{\mathrm{reg}}(x_i)$, the first expression in \eqref{eq:EFU}. In the field energy the self-interaction appears as the divergent term $Nm_\varepsilon$, which is subtracted in the second expression.

\begin{lemma}[Energy as renormalized Dirichlet energy]\label{lem:EFU}
Let $(X,q)$ be a charged configuration on $\T$ with potential $U$. Then
\begin{align}
\EE(X)\lupref{eq:energy}{=}\frac12\sum_iq_iU_i^{\mathrm{reg}}(x_i)\lupref{eq:renorm}{=}\lim_{\varepsilon\to0}\Big(\frac1{2\sig_{n-1}}\int_{\hat\T\setminus\bigcup_iB_\varepsilon(x_i)}|\nabla U|^2-Nm_\varepsilon\Big).\label{eq:EFU}
\end{align}
In the notation of Definition~\ref{def:FI} below, the right-hand side is the renormalized Dirichlet energy $\FF(U)$.
\end{lemma}
\begin{proof}
Write $\Omega_\varepsilon=\hat\T\setminus\bigcup_iB_\varepsilon(x_i)$. By Lemma~\ref{lem:fourier}, near each $x_i$ we have $U=q_ig(\cdot-\hat x_i)+U_i^{\mathrm{reg}}$ with $U_i^{\mathrm{reg}}\in C^1$. Since $(X,q)$ is neutral, $U$ is harmonic in $\Omega_\varepsilon$, and in the Coulomb model $U$ and $\nabla U$ decay as $|x_3|\to\infty$. So Green's first identity on $\Omega_\varepsilon$ has boundary terms only on the small spheres (and only normal derivatives enter there):
\begin{align*}
\frac1{2\sig_{n-1}}\int_{\Omega_\varepsilon}|\nabla U|^2=-\frac1{2\sig_{n-1}}\sum_i\int_{\partial B_\varepsilon(\hat x_i)}U\,\partial_\rho U\,d\mathcal H^{n-1}=\frac12\sum_i\big(m_\varepsilon+q_iU_i^{\mathrm{reg}}(x_i)\big)+o(1),
\end{align*}
where $\partial_\rho$ is the radial derivative. The last equality follows by inserting the expansion of $U$ near $x_i$ and using \eqref{eq:renorm}. Subtracting $Nm_\varepsilon$ and letting $\varepsilon\to0$ shows that the limit exists and gives the second equality in \eqref{eq:EFU}. The first equality follows by inserting $U_i^{\mathrm{reg}}(x_i)=\sum_{j\ne i}q_jG(x_i-x_j)+q_iG^{\mathrm{reg}}$ (Definition~\ref{def:green}) and comparing with \eqref{eq:energy}.
\end{proof}

\medskip
In a cell with zero boundary values a single charge has a Green function. It is the local analog of the potential, and the checkerboard potential is made of such pieces (Lemma~\ref{lem:nodal}\,\ref{lem:nodal:green}).

\begin{definition}[Green function of a cell]\label{def:greencell}\leavevmode
Let $\Ome\CUS\R^2$ and $x\in\Ome$.
\begin{enumerate}
\item The \emph{Green function} of $\hat\Ome$ with pole $\hat x$ is the function $\psi_\Ome(\cdot,x)$, extended by $0$ to $\R^n\setminus\hat\Ome$, with
\begin{align}
  -\Delta\psi_\Ome(\cdot,x)=\sig_{n-1}\,\delta_{\hat x}\quad\text{in }\mathcal D'(\hat\Ome),\qquad
  \psi_\Ome(\cdot,x)-\chi\,g(\cdot-\hat x)\in W^{1,2}_0(\hat\Ome),\label{eq:Greeneq}
\end{align}
where $\chi\in C_c^\infty(\hat\Ome)$ is a cutoff with $\chi=1$ near $\hat x$. Thus $\psi_\Ome(\cdot,x)$ is defined on all of $\R^n$ and vanishes outside $\hat\Ome$; the formula $\psi_\Ome=g+H_\Ome$ below holds in $\hat\Ome$.
\item Its regular part (Definition~\ref{def:reg}, with the charge $+1$ at $x$) is denoted by $H_\Ome(\cdot,x)$,
\begin{align}
  \psi_\Ome(y,x)=g(y-\hat x)+H_\Ome(y,x),\qquad H_\Ome(x):=H_\Ome(\hat x,x).\label{eq:Green}
\end{align}
In the notation of Definition~\ref{def:reg}, $H_\Ome(\cdot,x)=\psi_\Ome(\cdot,x)^{\mathrm{reg}}$; we use the letter $H$ for brevity.
\item Let $(X,q)$ be a configuration of $k$ charges $q_j\in\{\pm1\}$ in $\Ome$. Its \emph{potential in $\Ome$} is $U_\Ome:=\sum_jq_j\psi_\Ome(\cdot,x_j)$, and its \emph{energy in the grounded domain $\Ome$} is
\begin{align}
\EE_\Ome(X,q):=\frac12\sum_{i\ne j}q_iq_j\,\psi_\Ome(\hat x_i,x_j)+\frac12\sum_iH_\Ome(x_i)=\frac12\sum_iq_i(U_\Ome)_i^{\mathrm{reg}}(x_i).\label{eq:EOme}
\end{align}
For a single unit charge at $x$ we write
\begin{align}
\EE_\Ome(x):=\tfrac12H_\Ome(x).\label{eq:EOmex}
\end{align}
\end{enumerate}
\end{definition}
Definition~\ref{def:greencell}\,(iii) is the analog of \eqref{eq:energy} in a grounded domain: $\psi_\Ome$ replaces $G$, and $H_\Ome$ replaces $G^{\mathrm{reg}}$. The second expression in \eqref{eq:EOme} follows from $(U_\Ome)_i^{\mathrm{reg}}(x_i)=\sum_{j\ne i}q_j\psi_\Ome(\hat x_i,x_j)+q_iH_\Ome(x_i)$.

\begin{lemma}[Green functions of cells]\label{lem:green}
Let $\Ome\CUS\R^2$ and $x\in\Ome$. The Green function $\psi_\Ome(\cdot,x)$ exists and is unique, and it does not depend on the choice of $\chi$. Moreover:
\begin{enumerate}
\item\label{G:pos} $\psi_\Ome(\cdot,x)>0$ in $\hat\Ome\setminus\{\hat x\}$; $\psi_\Ome(\cdot,x)\le g(\cdot-\hat x)$ in the Coulomb model, and in the log-gas model if $\Ome\subset B_1(x)$.
\item\label{G:conv} If $\Ome$ is convex, then $\psi_\Ome(\cdot,x)\in C^0(\R^n\setminus\{\hat x\})$ with $\psi_\Ome(\cdot,x)=0$ on $\partial\hat\Ome$, and $\Delta\psi_\Ome(\cdot,x)\ge0$ in $\mathcal D'(\R^n\setminus\{\hat x\})$.
\item\label{G:flux} If $\Ome$ is convex, there is a nonnegative Radon measure $\nu$ on $\partial\hat\Ome$, the boundary flux, with $-\Delta\psi_\Ome=\sig_{n-1}\delta_{\hat x}-\nu$ in $\mathcal D'(\R^n)$ and $\nu(\partial\hat\Ome)=\sig_{n-1}$. If $\partial\Ome$ is piecewise smooth, then $\nu=|\partial_{\mathbf n}\psi_\Ome|\,\mathcal H^{n-1}\llcorner\partial\hat\Ome$, where $|\partial_{\mathbf n}\psi_\Ome|$ is the jump of the normal derivative of $\psi_\Ome$ across $\partial\hat\Ome$. For every bounded and continuous $\xi$ on $\R^n$ with $\nabla\xi\in L^2(\R^n)$ and $\xi\in W^{1,\infty}(B_\delta(\hat x))$ for some $\delta>0$,
\begin{align}
\int_{\R^n}\nabla\psi_\Ome\cdot\nabla\xi=\sig_{n-1}\xi(\hat x)-\int\xi\,d\nu .\label{eq:greencol}
\end{align}
\end{enumerate}
\end{lemma}
\begin{proof}
The proof is given in Appendix~\ref{app:green}.
\end{proof}

\subsection{The checkerboard and its nodal structure}\label{subsec:cb}
\begin{figure}[t]
\centering
\subfig{\includegraphics{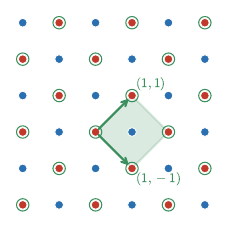}}{a}\hspace{3em}
\subfig{\includegraphics{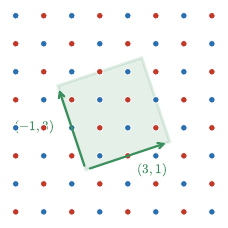}}{b}
\caption{Compatible tori (Lemma~\ref{lem:compatible}). (a) The checkerboard is invariant under the translations in $D_2$ (rings), which are spanned by $(1,1)$ and $(1,-1)$; a period cell has area $2$. (b) A compatible torus: $\Lambda\subset D_2$ is spanned by $(3,1)$ and $(-1,3)$, and the torus carries $10$ ions.}
\label{fig:torus}
\end{figure}

The checkerboard is the charged configuration
\begin{align}
  \CC:=(\Z^2,q),\qquad q(m,n):=(-1)^{m+n};\label{eq:checkerboard}
\end{align}
where only the positions matter, we use $\CC$ also for the point set $\Z^2$. The point set $\Z^2$ is invariant under all translations in $\Z^2$, the charged configuration $\CC$ only under those in
\begin{align}
  D_2:=\{(m,n)\in\Z^2:m+n\text{ even}\}.\label{eq:D2}
\end{align}
We call the torus $\T=\R^2/\Lambda$ \emph{compatible} if $\Lambda\subset\mathsf RD_2$ for some rotation $\mathsf R$. Then every translation by a vector of $\Lambda$ preserves the charges of $\mathsf R\CC+a$, so that $\mathsf R\CC+a$ is a charged configuration on $\T$ (Fig.~\ref{fig:torus}). By the following lemma, its energy per pair of ions does not depend on $\Lambda$, $a$ and $\mathsf R$; we denote it by $\esq$.

\begin{lemma}[Compatible tori]\label{lem:compatible}
  A rotated and translated checkerboard $\mathsf R\CC+a$ is $\Lambda$-periodic
  as a charged configuration if and only if $\Lambda\subset\mathsf RD_2$. In that case
  there is a number $\esq$, independent of $\Lambda$, $a$ and $\mathsf R$, such that the energy of $\mathsf R\CC+a$, read as a configuration on $\R^2/\Lambda$, is
  \begin{align}
    \EE_\Lambda(\mathsf R\CC+a)=N\esq.\label{eq:compatible}
  \end{align}
\end{lemma}
\begin{proof}
  The translations preserving $\CC$ with its charges are exactly those in $D_2$, which gives the first statement. The energy is invariant under rotations and translations of the whole configuration, so let $\mathsf R=\mathrm{id}$, $a=0$ and $\Lambda\subset D_2$. The potential $U$ of $\CC$ on $\R^2/D_2$ is $\Lambda$-periodic and is the potential of $\CC/\Lambda$, as in the proof of Lemma~\ref{lem:setting}\,\ref{lem:setting:rep}, so by Lemma~\ref{lem:EFU} the energy per ion is $\frac12q_iU_i^{\mathrm{reg}}(x_i)$ computed from this $U$. It is the same for all $\Lambda\subset D_2$, and for all ions, since the translation by $e_1$ maps $\CC$ to itself with reversed charges and so preserves $q_iU_i^{\mathrm{reg}}(x_i)$. Hence $\EE_\Lambda(\CC)=N\esq$ with $\esq:=q_iU_i^{\mathrm{reg}}(x_i)$, the energy per pair of ions.
\end{proof}

\begin{figure}[t]
\centering
\subfig{\includegraphics{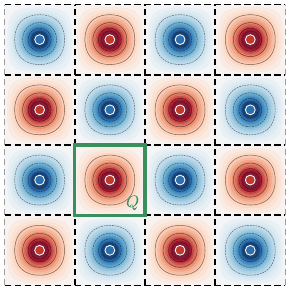}}{a}\hspace{3em}
\subfig{\includegraphics{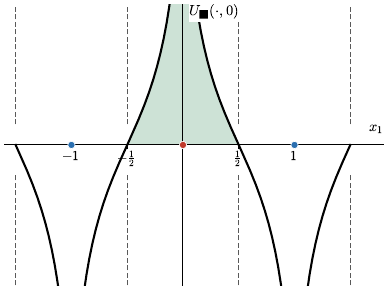}}{b}
\caption{Nodal structure of the checkerboard (log-gas model). (a) The potential $\Usq$ is zero on the edges of the squares (dashed); the square $Q$ is marked. (b) $\Usq$ along the row $x_2=0$; in $Q$ it equals $\psi_Q(\cdot,0)$ (shaded).}
\label{fig:nodal}
\end{figure}

\medskip
We show that the potential of the checkerboard vanishes on all edges of the square cells. Let $\Usq$ be the potential of the checkerboard $\CC$ with the positive ion at the origin. Since $\CC$ is periodic with respect to $D_2$, with one positive ion at $0$ and one negative ion at $e_1=(1,0)$ per period, it is given by \eqref{eq:U} on the torus $\R^2/D_2$,
\begin{align}
\Usq(Y)=\mathcal G_{D_2}(Y)-\mathcal G_{D_2}(Y-\hat e_1),\qquad Y\in\R^n,\label{eq:Usqdef}
\end{align}
regarded as a $D_2$-periodic function on $\R^n$. The following symmetry observation is the starting point of the whole construction (Fig.~\ref{fig:nodal}).

\begin{lemma}[Checkerboard potential]\label{lem:nodal}\leavevmode
\begin{enumerate}
\item\label{lem:nodal:zero}\label{lem:nodal:green} $\Usq=0$ on $\hat\ell$ for all lines $\ell=\{x_1=k+\frac12\}$ and $\ell=\{x_2=l+\frac12\}$, $k,l\in\Z$. These lines are the edges of the Voronoi cells of $\CC$. In particular,
\begin{align}
\Usq=\psi_Q(\cdot,0)\quad\text{in }\hat Q.\label{eq:Usqpsi}
\end{align}
\item\label{lem:nodal:corner} For every corner $c=(k+\frac12,l+\frac12)$, $k,l\in\Z$, of the squares
\begin{align}
\nabla\Usq=0\quad\text{on }\hat c\qquad\text{(corner identity)}.\label{eq:corner}
\end{align}
\item\label{lem:nodal:fourier} (Fourier expansion) For $x_3\ne0$ in the Coulomb model, and in the log-gas model (with $x_3$ absent, the series converging in $L^2$),
\begin{align}
\Usq(x)=4\sum_{p,q\text{ odd}>0}\hat g\big(\pi(p,q)\big)\cos(\pi px_1)\cos(\pi qx_2)\,e^{-\pi\sqrt{p^2+q^2}\,|x_3|},\label{eq:UsqM1}
\end{align}
where $\hat g$ is as in \eqref{eq:GLambda} and the exponential is absent for $n=2$. Explicitly, $\hat g(\pi(p,q))=\frac2{\pi(p^2+q^2)}$ for $n=2$ and $=\frac2{\sqrt{p^2+q^2}}$ for $n=3$. In the Coulomb model, $\Usq$ and all its derivatives decay like $e^{-\pi\sqrt2|x_3|}$ as $|x_3|\to\infty$, uniformly in $(x_1,x_2)$.
\end{enumerate}
\end{lemma}
\begin{proof}
\textit{(i):} The reflection $(x_1,x_2)\mapsto(1-x_1,x_2)$ maps $\Z^2$ to itself and $(m,n)\mapsto(1-m,n)$ changes the parity of $m+n$. So it maps $\CC$ to itself with all charges reversed, and
\begin{align}
\Usq(1-x_1,x_2)=-\Usq(x_1,x_2),\label{eq:odd}
\end{align}
since both sides are potentials of the same charged set: their difference is periodic and harmonic in $\R^n$, so it is constant in the log-gas model, hence zero by the zero mean, and in the Coulomb model it tends to $0$ as $|x_3|\to\infty$ by \eqref{eq:GLambda} and vanishes by the maximum principle. Hence $\Usq=0$ on $\hat\ell$ for the line $\ell=\{x_1=\tfrac12\}$. The translations by $(1,0)$ and $(0,1)$ also reverse the charges, and the rotation by $\frac\pi2$ preserves them, which gives all other lines. For \eqref{eq:Usqpsi}, the function $\Usq-g$ is harmonic in $\hat Q$, since all other charges of $\CC$ lie outside $\hat Q$, and $\Usq$ vanishes on $\partial\hat Q$. In the Coulomb model, $\Usq$ and $\nabla\Usq$ also decay as $|x_3|\to\infty$ by \eqref{eq:GLambda}. Hence $\Usq-\chi g\in W^{1,2}_0(\hat Q)$ for a cutoff $\chi$ as in Definition~\ref{def:greencell} (by truncation, as in the remark after Definition~\ref{def:admissible}), and by the uniqueness in Lemma~\ref{lem:green}, $\Usq=\psi_Q(\cdot,0)$ in $\hat Q$.

\medskip
\textit{(ii):} By (i), $\Usq$ vanishes on two transversal lines through $c$, so both derivatives in the plane vanish at $c$. In the Coulomb model $\Usq$ also vanishes along the vertical line $\hat c$, so the derivative in $x_3$ vanishes on $\hat c$ as well.

\medskip
\textit{(iii):} The checkerboard is $2\Z^2$-periodic, so $\Usq$ is its potential on the torus $\R^2/2\Z^2$, which has area $4$, dual lattice $\pi\Z^2$ and carries two positive and two negative ions. For $k=\pi(p,q)$ the four charges have the Fourier coefficient $\sum_jq_je^{-ik\cdot x_j}=(1-(-1)^p)(1-(-1)^q)$, which equals $4$ if $p$ and $q$ are odd and vanishes otherwise. So by \eqref{eq:GLambda}, and with the factor $e^{-|k||x_3|}$ from the harmonic extension in the Coulomb model, $\Usq=\frac14\sum_{p,q\text{ odd}}4\,\hat g(k)\,e^{-|k||x_3|}e^{ik\cdot x}$ with $|k|=\pi\sqrt{p^2+q^2}$. Summing over the signs of $p$ and $q$ turns $e^{ik\cdot x}$ into $4\cos(\pi px_1)\cos(\pi qx_2)$ and gives \eqref{eq:UsqM1}. The decay follows from the factor $e^{-\pi\sqrt{p^2+q^2}|x_3|}\le e^{-\pi\sqrt2|x_3|}$ and the polynomial growth of the derivatives of each term.
\end{proof}

\medskip
As a consequence, each ion of the checkerboard sees, inside its own square, exactly the potential of a single charge in a grounded square box.

\begin{corollary}[Energy of the checkerboard]\label{cor:dirichletcell}
The energy of the checkerboard per pair of ions is
\begin{align}
  \esq=2\EE_Q(0)=H_Q(0)=\begin{TC}
  \log\dfrac{\sqrt2}{\varpi}=-0.617\ldots & (n=2),\\[4pt]
  -\Msq,\qquad \Msq=1.615\ldots & (n=3),
  \end{TC}\label{eq:esqsq}
\end{align}
where $\varpi$ is the lemniscate constant and $\Msq$ is the Madelung constant of the checkerboard.
\end{corollary}
\begin{proof}
\textit{Step 1: $\esq=2\EE_Q(0)=H_Q(0)$.} By Lemma~\ref{lem:nodal}\,\ref{lem:nodal:green}, $H_Q(\cdot,0)$ is the regular part of $\Usq$ at $0$. The energy per ion is $\frac12q_iU_i^{\mathrm{reg}}(x_i)$, which by symmetry equals $\EE_Q(0)$ for every ion, so the energy per pair of ions is $2\EE_Q(0)$.

\medskip
\textit{Step 2: $n=3$.} By Step 1, $\Msq:=-\esq=-H_Q(0)$. This is the Madelung constant of the checkerboard, up to the sign convention: $-\esq$ is the binding energy per pair of ions at nearest-neighbor distance $1$. The digits shown are certified in Theorem~\ref{thm:const}.

\medskip\textit{Step 3: $n=2$.} By Step~1 and Lemma~\ref{lem:confrad} in Appendix~\ref{app:constants}, $\esq=H_Q(0)=\log\frac{\sqrt2}\varpi$; the proof of Lemma~\ref{lem:confrad} is a classical computation with the conformal map of the square.
\end{proof}

\subsection{Duality and test potentials}\label{sec:duality}

The duality lemma turns every test potential into a lower bound for the energy. To bound the energy from below we compare the potential $U$ with simpler functions that have the same singularities at the charges. These \emph{test potentials} need not be harmonic, so they can be assembled from local pieces such as Green functions of cells.

\begin{definition}[Test potentials]\label{def:admissible}
Let $\Ome$ be either the torus $\T$ or a domain $\Ome\CUS\R^2$, and let $(X,q)$ be a configuration of $k$ charges $\pm1$ in $\Ome$; if $\Ome=\T$, it is a charged configuration, so it is neutral and $k=2N$. A function $V\in W^{1,2}_{\mathrm{loc}}(\hat\Ome\setminus\{\hat x_1,\dots,\hat x_k\})$ is an \emph{admissible test potential} if $\nabla V\in L^2\big(\hat\Ome\setminus\bigcup_iB_\varepsilon(x_i)\big)$ for every $\varepsilon>0$, $V_i^{\mathrm{reg}}\in W^{1,\infty}(B_\delta(\hat x_i))$ for each $i$ and some $\delta>0$, and, if $\Ome\ne\T$,
\begin{align*}
V-\chi\sum_iq_i\,g(\cdot-\hat x_i)\in W^{1,2}_0(\hat\Ome)
\end{align*}
for a cutoff $\chi\in C_c^\infty(\hat\Ome)$ with $\chi=1$ near the charges.
\end{definition}
For a single unit charge at $x\in\Ome\CUS\R^2$ we speak of a test potential for
$\Ome$ with pole $x$. If $\Ome\ne\T$, no neutrality is needed, since the flux of
the charges leaves through $\partial\hat\Ome$
(Lemma~\ref{lem:green}\,\ref{G:flux}). No regularity of $\partial\Ome$ is
assumed. If $V$ is continuous on
$\overline{\hat\Ome}\setminus\{\hat x_1,\dots,\hat x_k\}$ and vanishes on
$\partial\hat\Ome$, the boundary condition
$V-\chi\sum_iq_ig(\cdot-\hat x_i)\in W^{1,2}_0(\hat\Ome)$ follows from the other
two conditions, so only the integrability of $\nabla V$ and the regularity of
$V_i^{\mathrm{reg}}$ need to be checked. Indeed,
$V_1:=V-\chi\sum_iq_ig(\cdot-\hat x_i)$ is then continuous on
$\overline{\hat\Ome}$, vanishes on $\partial\hat\Ome$ and has
$\nabla V_1\in L^2(\hat\Ome)$; in the Coulomb model also $V_1\in L^2(\hat\Ome)$
by the Poincar\'e inequality on horizontal slices. So the truncations
  $(V_1-\delta)_+-(V_1+\delta)_-$, multiplied in the Coulomb model by
  $\eta(x_3/Z)$ with $\eta\in C_c^\infty(\R)$, $0\le\eta\le1$ and $\eta=1$ near
  $0$, have compact support in $\hat\Ome$ and converge to $V_1$ in
  $W^{1,2}(\hat\Ome)$ as $\delta\to0$ and $Z\to\infty$.

By Lemma~\ref{lem:EFU}, the energy is the renormalized Dirichlet energy of the potential $U$. We define this field energy for all test potentials, together with the dual functional, the work of the charges in the regular part of the potential minus the field energy, which gives lower bounds.

\begin{definition}[Renormalized Dirichlet energy, dual functional]\label{def:FI}
In the setting of Definition~\ref{def:admissible}, for an admissible test potential $V$ we define
\begin{align}
\FF_\Ome(V)&:=\lim_{\varepsilon\to0}\Big(\frac1{2\sig_{n-1}}\int_{\hat\Ome\setminus\bigcup_iB_\varepsilon(x_i)}|\nabla V|^2-\frac k2\,m_\varepsilon\Big)&&\text{(renormalized Dirichlet energy)},\label{eq:dual}\\
\II_\Ome(V)&:=\sum_iq_iV_i^{\mathrm{reg}}(x_i)-\FF_\Ome(V)&&\text{(dual functional)}.\label{eq:IOme}
\end{align}
For $\Ome=\T$ we omit the index. Here $m_\varepsilon=g(\varepsilon)$ is the renormalization, normalized by \eqref{eq:renorm}.
\end{definition}
The limit in \eqref{eq:dual} exists; in general this is part of Lemma~\ref{lem:duality}. By the proof of Lemma~\ref{lem:EFU}, the potential $U$ is an admissible test potential on $\T$, and $\FF(U)=\EE(X)$.

\medskip
We would like to replace $U$ by a simpler potential $V=U+f$ with the same singularities. Expanding the square gives
\begin{align}
\FF(U+f)=\FF(U)+\sum_iq_if(\hat x_i)+\frac1{2\sig_{n-1}}\int_{\hat\T}|\nabla f|^2 .\label{eq:expandF}
\end{align}
The linear term has no sign, so the field energy of $V$ is neither an upper nor a lower bound for the energy. It is fixed only if $V$ has the same values at the charges as $U$, which is the setting of the Dirichlet principle. But the linear term is also the change of the work of the charges in the regular part of the potential. In the dual functional $\II$, the work minus the field energy, it cancels, and only the negative quadratic term remains. Hence the energy is the maximum of $\II$, attained at $U$. This is Thomson's principle in dual form (Lemma~\ref{lem:duality}).

\medskip
Gluing together test potentials of disjoint cells gives a test potential on the torus. The converse fails in general: the potential of an arbitrary configuration does not vanish on the boundaries of the cells, so it does not split into local pieces. The same principle holds for charges in a grounded domain $\Ome$, with the potential with zero boundary values in place of $U$ and the energy in $\Ome$ in place of the energy.

We write $U_\T:=U$ and $\EE_\T:=\EE$ for the potential and the energy on the torus, and $U_\Ome$, $\EE_\Ome$ for those in a domain $\Ome\CUS\R^2$ (Definition~\ref{def:greencell}). The potential $U_\Ome$ is an admissible test potential. The following lemma is inspired by~\cite[Lemma~3.4]{MS}.

\begin{lemma}[Duality]\label{lem:duality}
In the setting of Definition~\ref{def:admissible}, for every admissible test potential $V$,
\begin{align}
\EE_\Ome(X,q)=\II_\Ome(V)+\frac1{2\sig_{n-1}}\int_{\hat\Ome}|\nabla(U_\Ome-V)|^2\ \ge\ \II_\Ome(V),\label{eq:duality}
\end{align}
with equality if and only if $V-U_\Ome$ is constant; for $\Ome\ne\T$ the constant is $0$.
\end{lemma}

\begin{proof}
  Let $f=V-U_\Ome$. Then $\nabla f\in L^2(\hat\Ome)$, $f$ is Lipschitz near each
  charge, and $f\in W^{1,2}_0(\hat\Ome)$ if $\Ome\ne\T$. Let $\tilde\chi$ be a
  cutoff with $\tilde\chi=1$ near the charges and support in small balls around
  them. Green's formula on these balls and \eqref{eq:renorm} give
  $\int\nabla U_\Ome\cdot\nabla(\tilde\chi f)=\sig_{n-1}\sum_iq_if(\hat
  x_i)$. Since $U_\Ome$ is harmonic away from the charges,
  $\int\nabla U_\Ome\cdot\nabla((1-\tilde\chi)f)=0$: for $\Ome\ne\T$ by density,
  since $(1-\tilde\chi)f\in W^{1,2}_0(\hat\Ome)$, so no regularity of
  $\partial\Ome$ is needed; on $\T$ directly in the log-gas model, and in
    the Coulomb model after multiplication by a cutoff $\eta(x_3/Z)$, where
    $\eta\in C_c^\infty(\R)$ with $0\le\eta\le1$ and $\eta=1$ on $[-1,1]$, and
    letting $Z\to\infty$, since $U$ and $\nabla U$ decay exponentially as
  $|x_3|\to\infty$ by the Fourier series of $\mathcal G$
  (Appendix~\ref{app:fourier}), while $\|f(\cdot,x_3)\|_{L^2(\T)}$ grows at most
  like $|x_3|^{1/2}$. Together,
\begin{align}
\frac1{\sig_{n-1}}\int_{\hat\Ome}\nabla U_\Ome\cdot\nabla f=\sum_iq_if(\hat x_i)=\sum_iq_i\big(V_i^{\mathrm{reg}}-(U_\Ome)_i^{\mathrm{reg}}\big)(x_i).\label{eq:mixed}
\end{align}
Next, $\FF_\Ome(U_\Ome)=\EE_\Ome(X,q)$. For $\Ome=\T$ this is Lemma~\ref{lem:EFU}. For $\Ome\ne\T$, where $\EE_\Ome$ is defined through Green functions (Definition~\ref{def:greencell}), the proof of Lemma~\ref{lem:EFU} applies verbatim: $U_\Ome$ is harmonic in $\hat\Ome$ away from the charges, and the boundary term on $\partial\hat\Ome$ vanishes since $U_\Ome-\chi\sum_iq_ig(\cdot-\hat x_i)\in W^{1,2}_0(\hat\Ome)$. This gives $\FF_\Ome(U_\Ome)=\frac12\sum_iq_i(U_\Ome)_i^{\mathrm{reg}}(x_i)=\EE_\Ome(X,q)$ by \eqref{eq:EOme}. Since $V=U_\Ome+f$ and $\nabla f\in L^2(\hat\Ome)$, expanding $|\nabla V|^2=|\nabla U_\Ome|^2+2\nabla U_\Ome\cdot\nabla f+|\nabla f|^2$ in \eqref{eq:dual} gives, with the same renormalization $\frac k2m_\varepsilon$ on both sides,
\begin{align*}
\FF_\Ome(V)=\FF_\Ome(U_\Ome)+\frac1{\sig_{n-1}}\int_{\hat\Ome}\nabla U_\Ome\cdot\nabla f+\frac1{2\sig_{n-1}}\int_{\hat\Ome}|\nabla f|^2 .
\end{align*}
Inserting this into \eqref{eq:IOme},
\begin{align*}
\II_\Ome(V)&=\sum_iq_iV_i^{\mathrm{reg}}(x_i)-\FF_\Ome(U_\Ome)-\frac1{\sig_{n-1}}\int_{\hat\Ome}\nabla U_\Ome\cdot\nabla f-\frac1{2\sig_{n-1}}\int_{\hat\Ome}|\nabla f|^2\\
&\upref{eq:mixed}{=}\sum_iq_iV_i^{\mathrm{reg}}(x_i)-\FF_\Ome(U_\Ome)-\sum_iq_i\big(V_i^{\mathrm{reg}}-(U_\Ome)_i^{\mathrm{reg}}\big)(x_i)-\frac1{2\sig_{n-1}}\int_{\hat\Ome}|\nabla f|^2\\
&=\sum_iq_i(U_\Ome)_i^{\mathrm{reg}}(x_i)-\FF_\Ome(U_\Ome)-\frac1{2\sig_{n-1}}\int_{\hat\Ome}|\nabla f|^2\\
&\upref{eq:EOme}{=}2\EE_\Ome(X,q)-\EE_\Ome(X,q)-\frac1{2\sig_{n-1}}\int_{\hat\Ome}|\nabla f|^2 ,
\end{align*}
using $\FF_\Ome(U_\Ome)=\EE_\Ome(X,q)$, which is \eqref{eq:duality}. The integral vanishes if and only if $f$ is constant, and for $\Ome\ne\T$ a constant in $W^{1,2}_0(\hat\Ome)$ is $0$.
\end{proof}

\section{Proofs of the main results}\label{sec:proof}

We carry out Steps~1 to~3 of Section~\ref{subsec:idea} and combine them. Section~\ref{subsec:partition} introduces screening cells and proves the global bound \eqref{eq:idea1} and the planarity count \eqref{eq:idea3} (Steps~1 and~2). Section~\ref{sec:ray} proves the cell inequality \eqref{eq:idea2} (Step~3) with the ray transplant and the cell formula, using two inequalities for the ray densities that Section~\ref{sec:V} derives from their monotonicity by the maximum principle. Section~\ref{sec:proofs} combines the steps and proves Theorem~\ref{thm:main} and the lower bounds in Theorem~\ref{cor:large}.

\subsection{Screening cells and the global bound}
%\label{subsec:partition}
We define screening cells, prove the lower bound \eqref{eq:idea1} with the global test potential obtained by gluing the Green functions of the cells, and prove the planarity count \eqref{eq:idea3}.

\label{subsec:partition}The simplest test potentials glue the Green functions of disjoint cells $P_i\ni x_i$, one per ion. For $V=\sum_iq_i\psi_{P_i}(\cdot,x_i)$ there are no cross terms, and we obtain the \emph{partition bound}
\begin{align}
\EE(X)\upref{eq:duality}{\ge}\II(V)=\sum_{i=1}^{2N}\EE_{P_i}(x_i)\label{eq:partition}
\end{align}
(as in the proof of Theorem~\ref{thm:oppcell} below). It is sharp on the
checkerboard with its square cells, and discs of radius $\frac12$ give an
Onsager-type bound. But partition bounds do not see the charges. In the log-gas
model, by the isoperimetric inequality for the conformal radius~\cite{PSz}, a
cell contributes at most as much as a disc of the same area, so a partition
bound depends only on the area per ion. The triangular lattice with rows of
  alternating charge is an admissible competitor: it satisfies the hard core,
  and numerically its energy is higher than that of the checkerboard.  However,
  its area per ion is smaller, so in the log-gas model every partition bound for
  it, for every choice of the cells, is lower than $N\esq$. Hence partition
  bounds alone cannot prove Theorem~\ref{thm:main}. Instead of a partition we
  use cells that may overlap: the cells of like ions are allowed to overlap,
  which costs nothing, while the cells of opposite ions stay disjoint
  (Theorem~\ref{thm:oppcell}).

\begin{figure}[t]
\centering
\subfig{\includegraphics[width=0.46\textwidth]{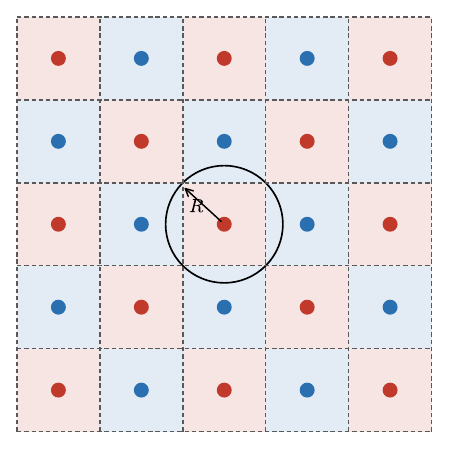}}{a}\hfill
\subfig{\includegraphics[width=0.46\textwidth]{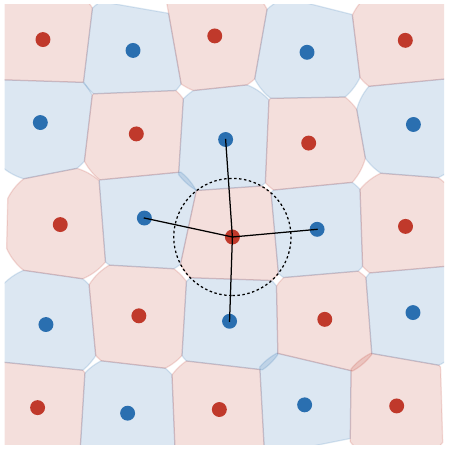}}{b}
\caption{Screening cells. (a) On the checkerboard they are the unit squares $D_i=x_i+Q$; dashed: the nodal lines, circle: radius $R$. (b) A perturbed configuration with the bonds at one ion and the disc $B_R$ (dashed): cells of opposite ions are disjoint, cells of like ions may overlap.}
\label{fig:oppcells}
\end{figure}

\medskip
On the checkerboard each ion is, electrostatically, alone in its unit square, since the potential vanishes on the edges (Lemma~\ref{lem:nodal}). For a general configuration we give each ion a cell in which it is screened in a similar way. Only opposite neighbors screen, since the bisector of an opposite pair is its nodal line. So we cut a disc around each ion only by the bisectors with its opposite neighbors. The cells adapt to the configuration, and cells of like ions may overlap; the overlaps enter the bound with a favorable sign (Fig.~\ref{fig:oppcells}). Unlike in Debye--H\"uckel theory, no screening length enters.

\medskip
Indices $i,k$ below refer to points of the periodic lift $\tilde X$.

\begin{definition}[Screening cells, bond graph]\label{def:opp}\leavevmode
\begin{enumerate}
\item The \emph{close opposite neighbors} of $x_i\in\tilde X$ are
\begin{align*}
N_i:=\{k:q_k=-q_i,\ |x_k-x_i|<\sqrt2\},\qquad n_i:=\#N_i .
\end{align*}
\item The \emph{screening cell} of $x_i$ is
\begin{align}
D_i:=\{y\in B_R(x_i):|y-x_i|<|y-x_k|\text{ for all }k\text{ with }q_k=-q_i\}.\label{eq:Di}
\end{align}
\item The \emph{bond graph} $\Gamma$ has vertex set $\tilde X$ and edges $\{i,k\}$ with $k\in N_i$. We write $|\Gamma|$ for the number of $\Lambda$-orbits of edges (bonds per period) and $\ell_b\in[1,\sqrt2)$ for the bond lengths.
\end{enumerate}
\end{definition}

\begin{figure}[t]
\centering
\includegraphics[scale=0.75]{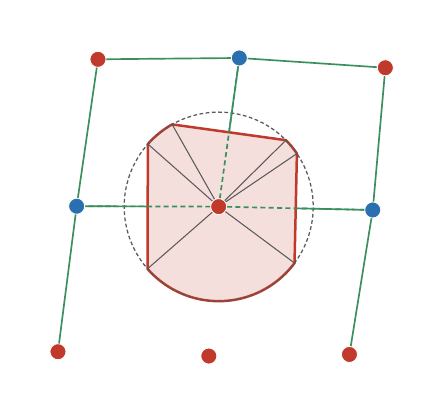}
\caption{A screening cell $D_i$ (shaded) in a perturbed configuration. It is the disc $B_R(x_i)$ (dashed) cut by the bisectors with the opposite neighbors closer than $\sqrt2$ (dashed bonds); the like ion below $x_i$ does not cut. Green: the bond graph. Thin lines: rays from $x_i$ to the corner points of $D_i$.}
\label{fig:cell}
\end{figure}

\medskip
Here $R=\frac1{\sqrt2}$. Since all nonzero periods have length at least $3$, an ion is not bonded to two images of the same ion, and the cells of an ion and of its images are disjoint. Let $X$ also denote a set of representatives of $\tilde X/\Lambda$. Each bond is counted once at each of its two endpoints, so for every function $\Phi$ of the bond length
\begin{align}
\sum_{i\in X}\sum_{k\in N_i}\Phi(|x_k-x_i|)=2\sum_{b}\Phi(\ell_b),\qquad\text{in particular}\qquad\sum_{i\in X}n_i=2|\Gamma|,\label{eq:bookkeeping}
\end{align}
where the sum on the right runs over the bonds per period. Fig.~\ref{fig:cell} shows a screening cell and the bond graph.

\begin{lemma}[Elementary properties]\label{lem:oppbasic}\leavevmode
\begin{enumerate}
\item $D_i=B_R(x_i)\cap\bigcap_{k\in N_i}\{y:|y-x_i|<|y-x_k|\}$: the disc is cut only by the bisectors with the close opposite neighbors, which have distances $\frac12|x_k-x_i|\in[\frac12,R)$ from $x_i$. In particular $D_i$ is convex and $B_{1/2}(x_i)\subset D_i\subset B_R(x_i)$.
\item Cells of opposite ions are disjoint: if $q_k=-q_i$, then $D_i\cap D_k=\emptyset$.
\item For the checkerboard $\CC$ we have $n_i=4$ and $D_i=x_i+Q$.
\end{enumerate}
\end{lemma}
\begin{proof}
\textit{(i):} The condition $|y-x_i|<|y-x_k|$ is equivalent to $(y-x_i)\cdot(x_k-x_i)<\frac12|x_k-x_i|^2$. For opposite $k$ with $|x_k-x_i|\ge\sqrt2$ the bisector has distance at least $R$ from $x_i$ and does not meet $B_R(x_i)$, so only $k\in N_i$ cut; there are finitely many since $\tilde X$ is $1$-separated, and their bisectors have distance at least $\frac12$ from $x_i$. Hence $D_i$ is the disc $B_R(x_i)$ cut by finitely many half-planes, which gives all claims.

\medskip
\textit{(ii):} $D_i$ lies in the open half-plane of points closer to $x_i$ than to $x_k$, and $D_k$ in the complementary one.

\medskip
\textit{(iii):} The four opposite neighbors at distance $1$ cut $B_R$ to the open square $x_i+Q$, whose corners lie on $\partial B_R(x_i)$; the next opposite ions are at distance $\sqrt5>\sqrt2$.
\end{proof}
The radius $\frac1{\sqrt2}$ is the smallest truncation radius for which $D_i=x_i+Q$ on $\CC$.

\begin{figure}[t]
\centering
\subfig{\includegraphics{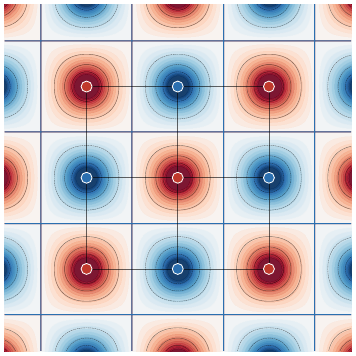}}{a}\hfill
\subfig{\includegraphics{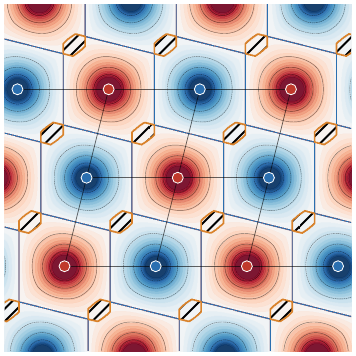}}{b}
\caption{Both layers of test potentials combined: the ray transplants glued over the screening cells (log-gas model). (a) On the checkerboard the cells are the squares and the test potential is $\Usq$, so the bound is an equality. (b) On a sheared checkerboard like cells overlap (hatched), and $W_{ij}>0$.}
\label{fig:testpot}
\end{figure}

\medskip
We now bound the energy from below by applying the duality lemma to the glued Green functions of the screening cells. Cells of like ions may overlap. Where they overlap, their fields partly cancel, the field energy of the glued potential decreases, and the bound increases by the \emph{overlap energy} $W_{ij}\ge0$ of the two cells. Fig.~\ref{fig:testpot} shows the test potential used in the proof of Theorem~\ref{thm:main}, built in Section~\ref{sec:ray}.

\begin{theorem}[Screening-cell bound]\label{thm:oppcell}
For each $i$ let $\psi_i:=\psi_{D_i}(\cdot,x_i)$, and let
\begin{align}
W_{ij}:=-\frac1{\sig_{n-1}}\int_{\R^n}\nabla\psi_i\cdot\nabla\psi_j,\qquad i\ne j.\label{eq:W}
\end{align}
Then $W_{ij}=W_{ji}$, $W_{ij}=0$ for opposite pairs and $W_{ij}\ge0$ for like pairs, and
\begin{align}
\EE(X)\ge\sum_{i=1}^{2N}\EE_{D_i}(x_i)+\sum_{\text{like pairs per period}}W_{ij},\label{eq:oppcell}
\end{align}
with equality if $(X,q)$ is a checkerboard on a compatible torus.
\end{theorem}
\begin{proof}
We apply Lemma~\ref{lem:duality} to the test potential
\begin{align}
V=\sum_{j\in\tilde X}q_j\psi_j,\label{eq:Vtest}
\end{align}
a locally finite, $\Lambda$-periodic sum, since the cells are uniformly bounded, $D_j\subset B_R(x_j)$ (Lemma~\ref{lem:oppbasic}(i)). Each $\psi_j$ is positive in its cell, continuous away from $\hat x_j$ and has locally square integrable gradient there (Lemma~\ref{lem:green}). Since the cells have radius at most $R<1$ and the ions have distance at least $1$, near $x_i$ only $\psi_i$ is nonzero. Hence $V$ is admissible, and
\begin{align}
V_i^{\mathrm{reg}}(x_i)=q_iH_{D_i}(x_i)\upref{eq:EOmex}{=}2q_i\EE_{D_i}(x_i).\label{eq:VregDi}
\end{align}

Expanding $|\nabla V|^2$, the field energy per period splits into the energies of the single cells (as in the proof of Lemma~\ref{lem:duality}) and the cross terms of pairs of cells,
\begin{align}
\FF(V)=\sum_i\EE_{D_i}(x_i)+\sum_{\{i,j\}}\frac{q_iq_j}{\sig_{n-1}}\int\nabla\psi_i\cdot\nabla\psi_j\upref{eq:W}{=}\sum_i\EE_{D_i}(x_i)-\sum_{\{i,j\}}q_iq_jW_{ij} .\label{eq:FVcells}
\end{align}
Here $-q_iq_jW_{ij}$ is the interaction energy of the fields of the cells of $x_i$ and $x_j$. For like pairs it lowers the field energy $\FF(V)$ by $W_{ij}$, and since the dual functional subtracts $\FF(V)$, it raises the bound by $W_{ij}$. The symmetry of $W_{ij}$ is clear from \eqref{eq:W}. For opposite pairs the cells are disjoint (Lemma~\ref{lem:oppbasic}(ii)), so $W_{ij}=0$. For like pairs we integrate by parts on $\hat D_i$: by Lemma~\ref{lem:green}\,\ref{G:flux}, $-\Delta\psi_i=\sig_{n-1}\delta_{\hat x_i}-\nu_i$ with the boundary flux $\nu_i=|\partial_{\mathbf n}\psi_i|\,\mathcal H^{n-1}\llcorner\partial\hat D_i$, where $\partial_{\mathbf n}$ is the outer normal derivative and the corners carry no flux. We apply \eqref{eq:greencol} for $\psi_i$ to $\xi=\chi\psi_j$, where $\chi\in C_c^\infty(\R^2)$ equals $1$ near $\bar D_i$ and vanishes near $x_j$ (extended constantly in $x_3$ in the Coulomb model). This is possible, since $x_j\notin\bar D_i$ and $x_i\notin\bar D_j$ (the cells have radius at most $R<1$): $\xi$ is bounded, continuous and vanishes near $\hat x_i$ by Lemma~\ref{lem:green}, and $\nabla\xi\in L^2(\R^n)$ by \eqref{eq:Greeneq}. Since $\nabla\psi_i=0$ outside $\hat D_i$, $\chi=1$ on the support of $\nu_i$, $\psi_j(\hat x_i)=0$ and $\psi_j\ge0$, this gives
\begin{align}
W_{ij}=\frac1{\sig_{n-1}}\int_{\partial\hat D_i}\psi_j\,|\partial_{\mathbf n}\psi_i|\,d\mathcal H^{n-1}\ge0.\label{eq:crossterm}
\end{align}
Thus $W_{ij}$ is the potential of cell $j$, weighted by the field that leaves cell $i$. Hence only like pairs remain in \eqref{eq:FVcells}, and the dual functional of $V$ is
\begin{align*}
\II(V)\upref{eq:IOme}{=}\sum_iq_iV_i^{\mathrm{reg}}(x_i)-\FF(V)\upref{eq:VregDi}{=}\sum_i2\EE_{D_i}(x_i)-\FF(V)\upref{eq:FVcells}{=}\sum_i\EE_{D_i}(x_i)+\sum_{\text{like}}W_{ij}.
\end{align*}
Now Lemma~\ref{lem:duality} gives \eqref{eq:oppcell}. On $\CC$ we have $D_i=x_i+Q$ by Lemma~\ref{lem:oppbasic}(iii); like cells meet at most in corners, so $W_{ij}=0$, and $V=\Usq$ by Lemma~\ref{lem:nodal}\,\ref{lem:nodal:green}, so equality holds.
\end{proof}

\medskip
The sign in \eqref{eq:crossterm} is the reason for cutting only by opposite ions. Overlaps of like cells enter the energy with a positive sign and can be dropped. Overlaps of cells of opposite ions would enter with the wrong sign, and the definition excludes them. Since all cells contain $B_{1/2}(x_i)$, the area obstruction for partition bounds \eqref{eq:partition} does not apply to \eqref{eq:oppcell}.

\begin{figure}[t]
\centering
\hspace*{\fill}%
\subfig{\includegraphics[scale=1.5,trim=11pt 23.5pt 20pt 5pt,clip]{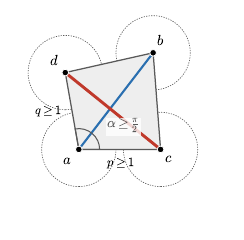}}{a}\hspace*{\fill}
\subfig{\includegraphics[scale=1.5,trim=33.5pt 22pt 34.5pt 11.5pt,clip]{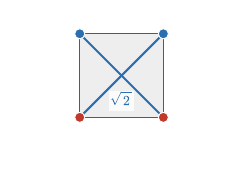}}{b}\hspace*{\fill}
\caption{Geometry of the bond graph. (a) Short opposite bonds cannot cross
  (Lemma~\ref{lem:planar}): an angle $\alpha\ge\frac\pi2$ of the quadrilateral
  gives $|c-d|\ge\sqrt{p^2+q^2}\ge\sqrt2$. (b) The radius $\sqrt2$ is
  sharp: both diagonals of a unit square join opposite charges and have length
  $\sqrt2$.}
\label{fig:planar}
\end{figure}

\medskip
The second ingredient is purely geometric: short opposite bonds cannot cross (Fig.~\ref{fig:planar}). The radius $\sqrt2$ cannot be enlarged: the diagonals of a unit square have length $\sqrt2$ and cross, and with charges $+,+,-,-$ around the square both diagonals join opposite charges.

\begin{lemma}[Planarity, bipartite Euler bound]\label{lem:planar}
Under \eqref{eq:H}, the bond graph $\Gamma$ is a $\Lambda$-periodic planar straight-line bipartite graph, and
\begin{align}
|\Gamma|\le4N,\qquad\text{equivalently}\qquad\sum_{i=1}^{2N}(n_i-4)\le0.\label{eq:planar}
\end{align}
\end{lemma}
\begin{proof}
We only use that the points of $\tilde X$ have mutual distance at least $1$ and that bonds have length less than $\sqrt2$.

\medskip
\textit{Step 1: Bonds do not cross.} Let $[a,b]\ne[c,d]$ be two bonds that meet in a point other than a common endpoint. If an endpoint of one lies on the other, say $c\in[a,b]$, $c\ne a,b$, then $|a-b|=|a-c|+|c-b|\ge2$, which is impossible. Two bonds with a common endpoint that are not collinear meet only there. Hence the bonds cross in a point interior to both, and $a,c,b,d$ are the vertices of a convex quadrilateral with diagonals $[a,b]$, $[c,d]$ and sides at least $1$. One of its angles, say $\alpha$ at $a$, is at least $\frac\pi2$, and with $p=|a-c|\ge1$, $q=|a-d|\ge1$ the law of cosines gives $|c-d|^2\ge p^2+q^2\ge2$, contradicting $|c-d|<\sqrt2$.

\medskip
\textit{Step 2: Counting.} By Step 1, $\Gamma$ is a simple planar graph, and it is bipartite since bonds join opposite charges. Let $P_M$ be a parallelogram made of $M^2$ fundamental cells of $\Lambda$. The subgraph $\Gamma_M$ induced on $\tilde X\cap P_M$ has $\mathsf V=2NM^2$ vertices and at most $2\mathsf V$ edges, by Euler's formula for simple planar bipartite graphs ($\mathsf E\le2\mathsf V-4$ if $\mathsf V\ge3$). It contains all edges of $M^2$ copies of a fundamental set of bonds, except those with an endpoint within distance $\sqrt2$ of $\partial P_M$. There are $O(M)$ such points since $\tilde X$ is $1$-separated, and each has at most $14$ bonds, since the discs of radius $\frac12$ around its neighbors are disjoint and lie in $B_{\sqrt2+1/2}(x_i)$, so $n_i\le4(\sqrt2+\frac12)^2<15$. Hence $M^2|\Gamma|-O(M)\le4NM^2$, and $|\Gamma|\le4N$ follows as $M\to\infty$. Finally $\sum_in_i=2|\Gamma|$ by \eqref{eq:bookkeeping}.
\end{proof}

\medskip
In summary, the energy is bounded below by the sum of the cell energies $\EE_{D_i}(x_i)$ (Theorem~\ref{thm:oppcell}), and $\sum_i(n_i-4)\le0$ (Lemma~\ref{lem:planar}). It remains to bound the energy of a single cell from below, independently of the configuration (Section~\ref{sec:ray}).

\subsection{Ray transplant and the cell inequality}\label{sec:ray}

We carry out Step~3: a lower bound for the energy $\EE_D(x)$ of a ray cell $D$ (Definition~\ref{def:raycell}) that depends only on its faces, obtained from an explicit local test potential in each cell. The idea is to use, in the cell version \eqref{eq:duality} of the duality lemma, the checkerboard potential deformed ray by ray so that it vanishes on $\partial D$. We first describe ray cells and how their rays are matched with those of the square, then the transplant, and then its energy, which is an integral over directions of functions of one variable computed from the checkerboard alone, the \emph{ray densities}. The cell bound uses two inequalities for them (Proposition~\ref{prop:reduction}), which are proved in Section~\ref{sec:V}.

\medskip
In the square $Q$ we use polar coordinates $(r,\theta)$ around the ion at the origin, with $\theta$ measured from the direction $(1,0)$ of a nearest neighbor, and in the Coulomb model the additional variable $x_3$. By symmetry it suffices to consider $\theta\in[0,\frac\pi4]$. The ray of $Q$ at angle $\theta$ leaves the square $Q$ at distance
\begin{align}
t(\theta):=\frac1{2\cos\theta}\in[\tfrac12,R].\label{eq:t}
\end{align}
We extend $t$ to $[0,2\pi]$ by the symmetry of $Q$.

\medskip
The cells we meet are squares with faces moved and corners cut off. We describe them by their rays from the ion.

\begin{definition}[Ray cell]\label{def:raycell}
\leavevmode
\begin{enumerate}
\item A \emph{ray cell} with center $x$ and $n$ faces at distances $\delta_1,\dots,\delta_n\in[\frac12,R)$ is a set
\begin{align*}
D=B_R(x)\cap H_1\cap\dots\cap H_n,
\end{align*}
where $H_k$ is an open half-plane containing $x$ whose boundary line, the $k$-th \emph{face}, has distance $\delta_k$ from $x$.
\item Its \emph{radial function} $\tau\colon[0,2\pi)\to[\frac12,R]$ is given by $\partial D=\{x+\tau(\omega)e^{i\omega}:\omega\in[0,2\pi)\}$, where $\omega$ is the polar angle around $x$.
\item Its \emph{angle map} is $\theta(\omega):=t^{-1}(\tau(\omega))\in[0,\frac\pi4]$: the checkerboard ray at angle $\theta(\omega)$ has the same length as the ray of $D$ in direction $\omega$.
\end{enumerate}
\end{definition}

A ray cell is convex, and $B_{1/2}(x)\subset D\subset B_R(x)$. Every screening cell is a ray cell by Lemma~\ref{lem:oppbasic}(i); this is the only property of screening cells used in Sections~\ref{sec:ray}--\ref{sec:V}. The angle map matches rays by length only; no orientation of $D$ relative to $Q$ is involved. The angles $\omega$ split into the \emph{sectors} of the faces, the directions in which a face is seen, and arcs, where $\tau=R$ and $\theta(\omega)=\frac\pi4$.

\medskip
\begin{figure}[t]
\centering
\subfig{\setlength{\unitlength}{1pt}\begin{picture}(119.7,113.9)\put(0,0){\includegraphics[trim=24pt 82.6pt 0pt 0pt,clip]{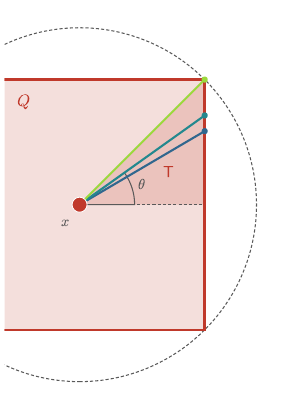}}\put(3,64){\color[RGB]{192,57,43}$Q$}\end{picture}}{a} %
\hspace{1.5em} %
\subfig{\setlength{\unitlength}{1pt}\begin{picture}(119.7,113.9)\put(0,0){\includegraphics[trim=24pt 82.6pt 0pt 0pt,clip]{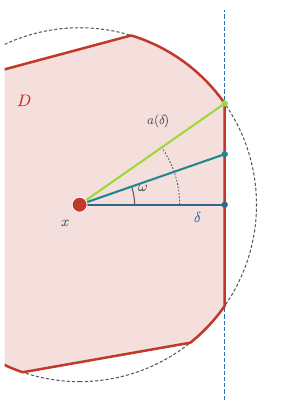}}\put(3,64){\color[RGB]{192,57,43}$D$}\end{picture}}{b} %
\hspace{1.5em} %
\subfig{\includegraphics[height=113.9pt]{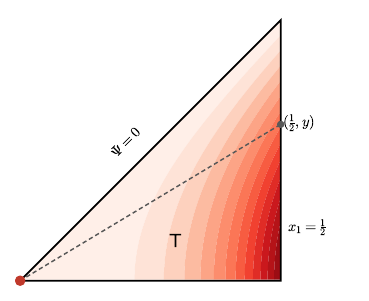}}{c}
\caption{(a) Rays in the square $Q$. (b) Rays in a ray cell $D$ with three faces, in coordinates where the face on the right, at distance $\delta$, is perpendicular to $(1,0)$. Only the upper half sector $0\le\omega<a(\delta)$ of this face is shown; its rays are matched with rays of $Q$ in the triangle $\mathsf T$. Rays of the same color have the same length. The extremal rays of the half sector are matched with the ray $\cos\theta=\frac1{2\delta}$ and with the diagonal; the middle rays show a general pair, $\cos\theta=\cos\omega/(2\delta)$. (c) The triangle $\mathsf T$ and the boundary values used in Lemma~\ref{lem:Vsign}. On the diagonal $\Psi=0$. On the face $x_1=\frac12$, by Lemma~\ref{lem:nodal}, $\Psi=-\partial_1\Usq\ge0$, $\partial_1\Psi=\partial_1\partial_2\Usq/(2x_2)\ge0$ and $\partial_2\Psi=-\partial_1\partial_2\Usq\le0$. Dashed: the ray that leaves $Q$ at $(\frac12,y)$. Shading: $\Psi$ in the log-gas model.}
\label{fig:transplant}
\end{figure}
On the sector of a face the angle map is explicit (Fig.~\ref{fig:transplant}). Fix a face at distance $\delta\in[\frac12,R)$ and rotate coordinates so that the face is perpendicular to $(1,0)$, like the face of $Q$ toward the nearest neighbor. Then $\omega$ is measured from the perpendicular to the face. The rays at $\pm\omega$ have the same length, so by reflection in the perpendicular it suffices to consider the half sector $\omega\in[0,a(\delta))$, where $a(\delta):=\arccos\frac\delta R$ is half the opening angle of the face. There the ray of $D$ has length $\delta/\cos\omega$. The rays of the half sector are matched with rays of $Q$ in the triangle $\mathsf T$ between the direction of the nearest neighbor and the diagonal (see \eqref{eq:prism} below).

\begin{lemma}[Angle map on a face]\label{lem:lip}
Let $D$ be a ray cell, and consider the half sector of a face at distance $\delta\in[\frac12,R)$ in the coordinates above. Then
\begin{align}
\cos\theta(\omega)=\frac{\cos\omega}{2\delta},\qquad\dot\theta(\omega)=\frac{\tan\omega}{\tan\theta(\omega)}\in[0,1].\label{eq:thetatheta}
\end{align}
In particular, $\theta$ is $1$-Lipschitz.
\end{lemma}
\begin{proof}
The ray of $Q$ at angle $\theta$ has length $t(\theta)=\frac1{2\cos\theta}$ by \eqref{eq:t}; equating with $\delta/\cos\omega$ gives the first identity.

Let $t=\delta/\cos\omega$, so that $\tan^2\omega=(t^2-\delta^2)/\delta^2$ and $\tan^2\theta=4t^2-1$. Differentiating the first identity gives $\sin\theta\,\dot\theta=\sin\omega/(2\delta)$, hence $\dot\theta=\tan\omega/\tan\theta\ge0$, and
\begin{align*}
\dot\theta^2=\frac{t^2-\delta^2}{\delta^2(4t^2-1)}\le\frac1{4\delta^2}\le1,
\end{align*}
since $4(t^2-\delta^2)\le4t^2-1$ is equivalent to $\delta\ge\frac12$. The quotient is of the form $\frac00$ only for $\delta=\frac12$ and $\omega=0$; then $\theta=\omega$ and $\dot\theta=1$.

On arcs $\theta\equiv\frac\pi4$. So $\theta$ is continuous and piecewise $C^1$, with $|\dot\theta|\le1$ on faces by the second identity and the reflection, and $\dot\theta=0$ on arcs. Since $\partial D$ consists of finitely many pieces, $\theta$ is $1$-Lipschitz.
\end{proof}

\medskip
To bound $\EE_D(x)$ from below we need a good test potential on the cell $D$. The checkerboard potential is optimal on the square. We therefore transplant it to the cell along rays from the ion: each ray of $D$ receives the profile of the checkerboard ray of the same length, so that the boundary values stay zero.

\begin{definition}[Transplant]\label{def:transplant}
The \emph{transplant} $\varphi_D$ of $\Usq$ to a ray cell $D$ is
\begin{align}
\varphi_D(x+re^{i\omega}):=\Usq\big(re^{i\theta(\omega)}\big)\quad(0\le r<\tau(\omega)),\qquad \varphi_D:=0\ \text{outside }\hat D ,\label{eq:transplant}
\end{align}
in the Coulomb model at every height $x_3$.
\end{definition}
It is continuous, because $\theta(\omega)$ depends only on $\tau(\omega)$, and $\varphi_D=0$ on $\partial D$ by Lemma~\ref{lem:nodal}, since $(\tau(\omega),\theta(\omega))$ is a point of $\partial Q$.

\medskip
It remains to compute the energy of the transplant. Since it copies checkerboard rays, we first split the energy of $\Usq$ along rays. For a function $f$ we put
\begin{align}
\langle f\rangle:=f\quad\text{(log-gas model)},\qquad\langle f\rangle:=\int_0^\infty f(\cdot,x_3)\,dx_3\quad\text{(Coulomb model)},\label{eq:avg}
\end{align}
the integral over the height, not an average, so that the formulas below hold in both models.

\medskip
We compute the Dirichlet energy of $\Usq$ ray by ray. For a direction $\theta$, with $t=t(\theta)$ the length of the ray in $Q$ (extended to $[0,2\pi]$ by symmetry), and $0<\varepsilon<\frac12$, let $P_\varepsilon:=(\varepsilon,t)$ with the measure $r\,dr$ in the log-gas model, and $P_\varepsilon:=\{(r,x_3):0<r<t,\ x_3>0,\ r^2+x_3^2>\varepsilon^2\}$ with the measure $r\,dr\,dx_3$ in the Coulomb model; functions are evaluated at $(re^{i\theta},x_3)$. Since $\Usq$ is even in $x_3$,
\begin{align}
\frac1{2\sig_{n-1}}\int_{\hat Q\setminus B_\varepsilon}|\nabla\Usq|^2=\frac1{4\pi}\int_0^{2\pi}\!\!\int_{P_\varepsilon}\Big((\partial_r\Usq)^2+(\partial_3\Usq)^2+\frac{(\partial_\theta\Usq)^2}{r^2}\Big)\,d\theta.\label{eq:split}
\end{align}
The angular part converges as $\varepsilon\to0$, since $\partial_\theta\Usq=\partial_\theta\Usq^{\mathrm{reg}}=O(r)$. The radial part diverges: near the ion $\Usq=g+\Usq^{\mathrm{reg}}$, and on every ray the singular part gives $\int_{P_\varepsilon}|\nabla g|^2=g(\varepsilon)+O(1)$ (Step~1 of the proof of Lemma~\ref{lem:rayid}). After the factor $\frac1{4\pi}$ and the integral over $\theta$, this is exactly the term $\frac12m_\varepsilon=\frac12g(\varepsilon)$ subtracted in the renormalized Dirichlet energy \eqref{eq:dual}. So we renormalize ray by ray, subtracting $g(\varepsilon)$ on each ray. The dual functional \eqref{eq:IOme} also contains the constant $\Usq^{\mathrm{reg}}(0)=\esq=\frac1{4\pi}\int_0^{2\pi}2\esq\,d\theta$, and we distribute it over the rays in the same way. This leads to the following definition, for which the cell formula \eqref{eq:cellformula} below has no constant term.

\begin{definition}[Ray densities]\label{def:raydens}
For $\theta\in[0,\frac\pi4]$ and $t=t(\theta)$ let
\begin{align}
j_r(\theta)&:=\frac1{4\pi}\Big(2\esq-\lim_{\varepsilon\to0}\Big(\int_{P_\varepsilon}\big((\partial_r\Usq)^2+(\partial_3\Usq)^2\big)-g(\varepsilon)\Big)\Big),\label{eq:jr}\\
j_\theta(\theta)&:=\frac1{4\pi}\int_0^t\big\langle(\partial_\theta\Usq)^2\big\rangle\,\frac{dr}r,\label{eq:e}
\end{align}
where the term with $\partial_3$ is absent in the log-gas model. The limit exists, uniformly in $\theta$, by Lemma~\ref{lem:rayid} in Appendix~\ref{app:rayC}.
\end{definition}
Here $j_\theta(\frac\pi4)=0$ by the diagonal symmetry. Since $g$ is radial, $\partial_\theta\Usq=\partial_\theta\Usq^{\mathrm{reg}}$, so $j_\theta$ is finite. So $4\pi j_r$ is $2\esq$ minus the renormalized radial energy of $\Usq$ along the ray, with the sign of the dual functional, and $j_\theta\ge0$ is the angular energy, both per unit angle.

Lemma~\ref{lem:rayid} also expresses $j_r$ through the regular part $\Usq^{\mathrm{reg}}=\Usq-g$ (Definition~\ref{def:reg}), by integrals without renormalization; this form is used in the numerical evaluation.

\medskip
The following formula is the heart of Step~3: the energy of the transplant is an integral over directions of the ray densities.

\begin{proposition}[Cell formula]\label{prop:cellformula}
Let $D$ be a ray cell with center $x$. Then its transplant $\varphi_D$ is an admissible test potential for $D$ with pole $x$, and
\begin{align}
\EE_D(x)\ge \II_D(\varphi_D)=\int_0^{2\pi}\Big(j_r(\theta(\omega))-j_\theta(\theta(\omega))\,\dot\theta(\omega)^2\Big)d\omega .\label{eq:cellformula}
\end{align}
Here $\dot\theta=d\theta/d\omega$. On arcs of $\partial B_R(x)$ the integrand equals $\beta:=j_r(\frac\pi4)$, the radial density of the diagonal ray. So $2\pi\beta$ is the bound \eqref{eq:cellformula} for the disc $B_R(x)$, the ray cell without faces, and $\beta$ is the bound per unit angle on arcs; by \eqref{eq:betagamma} below, $2\pi\beta=\frac12\esq+4\Fsq$, since the square $Q$ has four faces.
\end{proposition}
\begin{proof}
By translation we may assume $x=0$. We treat both models at once; in the log-gas model the variable $x_3$ and the terms with $\partial_3$ are absent.

\medskip
\textit{Step 1: Admissibility as test potential.} Let $T(re^{i\omega}):=re^{i\theta(\omega)}$, acting on the first two coordinates. Then $\varphi_D=\Usq\circ T$ on $\hat D$, $|T(X)|=|X|$, and $T$ maps $\bar D$ into $\bar Q$; since $\theta$ is $1$-Lipschitz (Lemma~\ref{lem:lip}), $T$ is Lipschitz. So $\varphi_D$ is continuous on $\overline{\hat D}\setminus\{0\}$ and vanishes on $\partial\hat D$ by Lemma~\ref{lem:nodal}\,\ref{lem:nodal:zero}. In polar coordinates
\begin{align}
|\nabla\varphi_D|^2=(\partial_r\Usq)^2+r^{-2}(\partial_\theta\Usq)^2\,\dot\theta(\omega)^2+(\partial_3\Usq)^2\le|\nabla\Usq|^2,\label{eq:gradphi}
\end{align}
evaluated at $T(X)$, since $|\dot\theta|\le1$. Let $h:=\Usq^{\mathrm{reg}}=\Usq-g$, which is harmonic in $\hat B_1$, since all other ions have distance at least $1$ from the origin. As $g\circ T=g$, we have $\varphi_D-g=h\circ T$, which is Lipschitz near $0$. Moreover $\nabla h$ is bounded on $\hat Q$, and in the Coulomb model $|\nabla h|=O(|x_3|^{-2})$, since $\nabla\Usq$ decays exponentially by Lemma~\ref{lem:nodal}\,\ref{lem:nodal:fourier}. So \eqref{eq:gradphi} with $|\nabla\Usq|\le|\nabla g|+|\nabla h|$ gives $\nabla\varphi_D\in L^2(\hat D\setminus B_\varepsilon(0))$ for every $\varepsilon>0$, and $\varphi_D$ is an admissible test potential for $D$ with pole $0$ (remark after Definition~\ref{def:admissible}).

\medskip
\textit{Step 2: Proof of \eqref{eq:cellformula}.} The inequality is \eqref{eq:duality}. We have
\begin{align*}
\II_D(\varphi_D)\upref{eq:IOme}{=}\varphi_D^{\mathrm{reg}}(0)-\FF_D(\varphi_D),\qquad\varphi_D^{\mathrm{reg}}(0)=\Usq^{\mathrm{reg}}(0)\upref{eq:esqsq}{=}\esq,
\end{align*}
where $\FF_D$ is the renormalized Dirichlet energy \eqref{eq:dual} for $\Ome=D$ and the single charge at $0$. In polar (cylindrical) coordinates the domain $\hat D\setminus B_\varepsilon$ consists of the points $(re^{i\omega},x_3)$ with $r<\tau(\omega)$ and $|(r,x_3)|>\varepsilon$, and on the ray of $D$ in direction $\omega$ the transplant $\varphi_D$ equals $\Usq$ on the ray of $Q$ at angle $\theta(\omega)$, of the same length $t=\tau(\omega)$. With $\sig_{n-1}=2\pi$ resp. $4\pi$, $m_\varepsilon=g(\varepsilon)$ and the symmetry in $x_3$, \eqref{eq:gradphi} gives
\begin{align*}
\FF_D(\varphi_D)=\lim_{\varepsilon\to0}\frac1{4\pi}\int_0^{2\pi}\Big[\int_{P_\varepsilon}\big((\partial_r\Usq)^2+(\partial_3\Usq)^2\big)-g(\varepsilon)+\dot\theta(\omega)^2\int_{P_\varepsilon}\frac{(\partial_\theta\Usq)^2}{r^2}\Big]d\omega,
\end{align*}
with $P_\varepsilon$ as before Definition~\ref{def:raydens} for $\theta=\theta(\omega)$. By \eqref{eq:jr} and the uniform convergence in Lemma~\ref{lem:rayid}, and by monotone convergence and \eqref{eq:e} for the angular term, the bracket converges to $2\big(\esq-2\pi j_r(\theta(\omega))+2\pi\dot\theta(\omega)^2j_\theta(\theta(\omega))\big)$, boundedly in $\omega$, since $|\dot\theta|\le1$. Hence
\begin{align*}
\II_D(\varphi_D)&=\esq-\frac1{2\pi}\int_0^{2\pi}\Big(\esq-2\pi j_r(\theta(\omega))+2\pi\dot\theta(\omega)^2j_\theta(\theta(\omega))\Big)d\omega\\
&=\int_0^{2\pi}\Big(j_r(\theta(\omega))-j_\theta(\theta(\omega))\,\dot\theta(\omega)^2\Big)d\omega,
\end{align*}
which is \eqref{eq:cellformula}. On arcs $\theta\equiv\frac\pi4$ and $\dot\theta(\omega)=0$, so it is $j_r(\frac\pi4)=\beta$.
\end{proof}

\medskip
On a face, $\beta$ minus the integrand of \eqref{eq:cellformula} is the cost of the face per unit angle.
\begin{definition}[Face cost]\label{def:facecost}
For $\delta\in[\frac12,R)$, $a(\delta)=\arccos\frac\delta R$ and $\omega\in[0,a(\delta))$ let $\theta=\theta(\omega)$ and $\dot\theta=\dot\theta(\omega)$ be given by \eqref{eq:thetatheta}. The \emph{face cost density} and the \emph{face cost} are
\begin{align}
f(\omega;\delta):=\beta-j_r(\theta)+j_\theta(\theta)\,\dot\theta^2,\qquad F(\delta):=2\int_0^{a(\delta)}f(\omega;\delta)\,d\omega,\label{eq:F}
\end{align}
and $F(\delta):=0$ for $\delta\ge R$, where $\beta=j_r(\frac\pi4)$ as in Proposition~\ref{prop:cellformula}.
\end{definition}
The factor $2$ accounts for the two half sectors of the face. So $F(\delta)$ is the energy cost of a face at distance $\delta$, measured against an arc of the circle $\partial B_R$. Since the opening angle $a(\delta)$ and the angle map \eqref{eq:thetatheta} are determined by $\delta$, the cost depends only on $\delta$, and not on the other faces of the cell or on the position of the face.

\medskip
\label{sec:cellineq}\label{subsec:ineq}The cell inequality uses two properties of the ray densities: every checkerboard ray is at most as expensive as the diagonal ray, and a face is most expensive at the checkerboard distance $\frac12$. We state them now and use them in the rest of this subsection; their proof is the content of Section~\ref{sec:V}.

\begin{proposition}[Ray inequalities]\label{prop:reduction}\leavevmode
In both models:
\begin{enumerate}
\item\label{red:jr} $j_r(\theta)\le\beta$ on $[0,\frac\pi4]$, strict for $\theta<\frac\pi4$.
\item\label{red:F} $F$ is strictly decreasing on $[\frac12,R]$, with $F'(\frac12)<0$ and $F(R)=0$. In particular $F(\delta)<\Fsq$ for $\delta\in(\frac12,R]$, and $\Fsq>0$.
\end{enumerate}
\end{proposition}
The proof of Proposition~\ref{prop:reduction} is given in Section~\ref{sec:V}.

\begin{figure}[t]
\centering
\subfig{\includegraphics[scale=0.796]{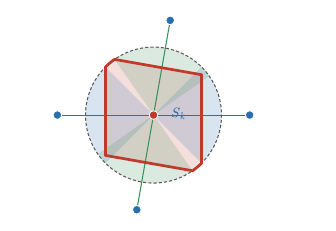}}{a} \hspace{0.5em} %
\subfig{\includegraphics[scale=1.15]{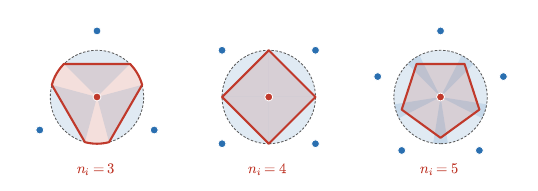}}{b}
\caption{The cell inequality (Proposition~\ref{prop:cell}). (a) Faces and their sectors $S_k$: arcs have the density $\beta$, and where sectors overlap only the active face counts. (b) Cells with three, four and five faces: missing faces leave arcs, four faces are sharp, and overlapping sectors give a gain.}
\label{fig:facecost}
\end{figure}

\medskip
We now prove the cell inequality, which gives \eqref{eq:idea2} for $D=D_i$. Heuristically, a cell differs from the full disc of radius $R$ by its faces, and each face lowers the cell energy by a fixed amount depending only on its distance. The point is that the faces can indeed be treated one by one: each face costs at most $F(\delta_k)$ compared with the full circle, even when faces cut each other. Fig.~\ref{fig:facecost} illustrates the cell inequality, and Fig.~\ref{fig:raydens}c shows the face cost $F$.

\begin{proposition}[Cell inequality]\label{prop:cell}
Let $D$ be a ray cell with center $x$ and $n$ faces at distances $\delta_1,\dots,\delta_n$. Then
\begin{align}
\EE_D(x)\ \ge\ \II_D(\varphi_D)\ \ge\ 2\pi\beta-\sum_{k=1}^nF(\delta_k)\ \ge\ \tfrac12\esq-\Fsq(n-4).\label{eq:cell}
\end{align}
For $D=Q$ all three inequalities are equalities; in particular the face cost of the square is
\begin{align}
\Fsq=F(\tfrac12)=\frac\pi2\,\beta-\frac18\,\esq .\label{eq:betagamma}
\end{align}
\end{proposition}
\begin{proof}
The first inequality is the cell formula, Proposition~\ref{prop:cellformula}. Let $J_D(\omega):=j_r(\theta(\omega))-j_\theta(\theta(\omega))\,\dot\theta(\omega)^2$ be its integrand.

\medskip
\textit{Second inequality.} For the $k$-th face let $\omega_k$ be the direction of the foot of the perpendicular from $x$, let $S_k:=\{|\omega-\omega_k|<a(\delta_k)\}$ be its sector, and $f_k(\omega):=f(|\omega-\omega_k|;\delta_k)$. The ray of $D$ in direction $\omega$ ends on an arc of $\partial B_R(x)$ if $\omega\notin\bigcup_kS_k$, and otherwise on the nearest face $k^*$ whose sector contains $\omega$. Hence $J_D(\omega)=\beta$ in the first case and $J_D(\omega)=\beta-f_{k^*}(\omega)$ in the second. Since $f_k\ge0$ by Proposition~\ref{prop:reduction}\,\ref{red:jr} and $j_\theta\ge0$, for almost every $\omega$
\begin{align}
\beta-J_D(\omega)\le\sum_{k:\,\omega\in S_k}f_k(\omega).\label{eq:pointwise}
\end{align}
Integrating over $\omega$ and using \eqref{eq:F} gives the second inequality. Where sectors overlap, all faces are charged, not only the active one; so a face that is cut or hidden by other faces costs its full $F(\delta_k)$.

\medskip
\textit{The square.} For $D=Q$ the four faces have distance $\frac12$ and sectors of half-width $a(\frac12)=\frac\pi4$, which cover the circle and overlap only in the corner directions. So \eqref{eq:pointwise} is an equality almost everywhere. Moreover $\varphi_Q=\Usq=\psi_Q$, so the first inequality is an equality, and
\begin{align*}
\tfrac12\esq\lupref{eq:esqsq}{=}\EE_Q(0)=\II_Q(\varphi_Q)=2\pi\beta-4\Fsq,
\end{align*}
which is \eqref{eq:betagamma}.

\medskip
\textit{Third inequality.} By Proposition~\ref{prop:reduction}\,\ref{red:F}, $F(\delta_k)\le\Fsq$, so by \eqref{eq:betagamma} $2\pi\beta-\sum_kF(\delta_k)\ge2\pi\beta-n\Fsq=\frac12\esq-\Fsq(n-4)$, with equality for $D=Q$.
\end{proof}

\subsection{Monotonicity along rays}\label{sec:V}

In this subsection we prove Proposition~\ref{prop:reduction}, which completes the proof of Proposition~\ref{prop:cell}. Both of its statements follow from a monotonicity of the ray densities (Theorem~\ref{thm:V}). The ray densities are integrals of squares, so no maximum principle applies to them directly. But their derivatives in $y$ are ray integrals of products of a single function $\Psi$ and its first derivatives (Lemma~\ref{lem:Vrep}), and $\Psi$ is harmonic in a space of higher dimension and has known boundary values. So its signs (Lemma~\ref{lem:Vsign}), and hence the monotonicity, follow from the maximum principle. Finally we write the face cost along the face and prove Proposition~\ref{prop:reduction}.

\begin{figure}[t]
\centering
\subfig{\includegraphics{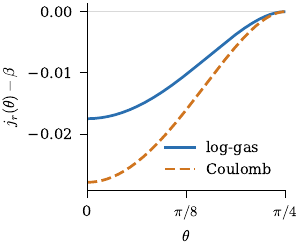}}{a}\hfill
\subfig{\includegraphics{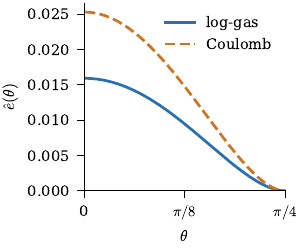}}{b}\hfill
\subfig{\includegraphics{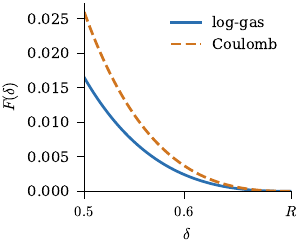}}{c}
\caption{The ray densities and the face cost in the log-gas model (solid) and the Coulomb model (dashed), computed numerically: (a) $j_r-\beta$ is increasing (Theorem~\ref{thm:V}\,\ref{V:jr}); (b) $\eh$ is decreasing (Theorem~\ref{thm:V}\,\ref{V:eh}); (c) the face cost $F$ decreases from $\Fsq>0$ to $F(R)=0$ (Proposition~\ref{prop:reduction}\,\ref{red:F}).}
\label{fig:raydens}
\end{figure}

\medskip
Let
\begin{align}
\eh(\theta):=\frac{j_\theta(\theta)}{\tan^2\theta},\qquad\theta\in(0,\tfrac\pi4].\label{eq:eh}
\end{align}
We regard $j_r$ and $\eh$ also as functions of $y:=\frac12\tan\theta\in[0,\frac12]$, the height of the point $(\frac12,y)$ at which the ray at angle $\theta$ leaves $Q$. Fig.~\ref{fig:raydens} shows both functions and the face cost $F$ in the two models.

\medskip
In this subsection points are written $(x_1,x_2)$ in the log-gas model and $(x_1,x_2,x_3)$ in the Coulomb model, and $\partial_1$, $\partial_2$ denote the derivatives in $x_1$, $x_2$. Let
\begin{align}
\mathsf T:= \big\{(x_1,x_2):0<x_2<x_1<\tfrac12\big\},\label{eq:prism}
\end{align}
and $\hat{\mathsf T}=\mathsf T$ in the log-gas model and $\hat{\mathsf T}=\mathsf T\times\R$ in the Coulomb model. The ray at angle $\theta\in[0,\frac\pi4]$ consists of the points $(\frac s2,sy)$, $0<s<1$, and as $(s,y)$ ranges over $(0,1)\times(0,\frac12)$, these points fill $\mathsf T$.

\begin{definition}[The function $\Psi$]\label{def:Psi}
In $\hat{\mathsf T}$ let
\begin{align}
\Psi:=\frac w{x_2},\qquad\text{where}\quad w:=\partial_\theta\Usq=x_1\partial_2\Usq-x_2\partial_1\Usq.\label{eq:Psi}
\end{align}
\end{definition}

Since $g$ does not depend on the angle, $w=\partial_\theta(\Usq-g)$ is harmonic in $\hat B_1$. By the symmetries of $\CC$, $\Usq$ is even in $x_2$ and invariant under $x_1\leftrightarrow x_2$, and in the Coulomb model even in $x_3$. So $w$ is odd in $x_2$, and $\Psi$ extends to a real-analytic function on $\hat B_1$ which is even in $x_2$.

\begin{lemma}[Ray densities in terms of $\Psi$]\label{lem:Vrep}
As functions of $y=\frac12\tan\theta\in[0,\frac12]$,
\begin{align}
\frac{d\eh}{dy}&=\frac1{8\pi}\int_0^1s^2\,\big\langle\Psi\,\partial_2\Psi\big\rangle\big(\tfrac s2,sy\big)\,ds,\label{eq:ehprime}\\
\frac{dj_r}{dy}&=\frac y{4\pi}\int_0^1s^2\,\big\langle\Psi\,\partial_1\Psi\big\rangle\big(\tfrac s2,sy\big)\,ds.\label{eq:jrprime}
\end{align}
Moreover, $j_r$ and $\eh$ are $C^1$ functions of $u=y^2$ on $[0,\frac14]$.
\end{lemma}
The proof is a computation and is given in Appendix~\ref{app:rayC}.

\medskip
The signs of $\Psi$ and its derivatives are fixed by their values on the boundary of $\mathsf T$ (Fig.~\ref{fig:transplant}c): $\Psi$ is zero on the diagonal, and on the face $\{x_1=\frac12\}$ Lemma~\ref{lem:nodal} expresses $\Psi$, $\partial_1\Psi$ and $\partial_2\Psi$ by derivatives of $\Usq$ whose signs follow from $\Usq>0$ in $Q$.

\begin{lemma}[Signs]\label{lem:Vsign}
In $\hat{\mathsf T}$,
\begin{align}
\Psi>0,\qquad\partial_1\Psi>0,\qquad\partial_2\Psi<0 .\label{eq:Vsign}
\end{align}
\end{lemma}
\begin{proof}
We write the proof in the Coulomb model; in the log-gas model the variable $x_3$ is dropped. All domains below are unbounded only in $x_3$, and by Lemma~\ref{lem:nodal}\,\ref{lem:nodal:fourier} all functions involved tend to $0$ as $|x_3|\to\infty$, uniformly; so the maximum principle applies as on bounded domains. Let $\Sigma:=\{x_1=\frac12,\ 0<x_2<\frac12\}\times\R$ be the part of the face that bounds $\hat{\mathsf T}$, and $Q^+:=(-\frac12,\frac12)\times(0,\frac12)$.

\medskip
\textit{Step 1: Signs of $\Usq$.} By Lemma~\ref{lem:nodal}\,\ref{lem:nodal:green} and Lemma~\ref{lem:green}\,\ref{G:pos}, $\Usq=\psi_Q(\cdot,0)>0$ in $\hat Q\setminus\{0\}$. Since $\Usq=0$ on $\partial\hat Q$, on the faces of $\hat Q$
\begin{align}
\partial_1\Usq\le0\ \text{ on }\{x_1=\tfrac12\},\qquad\partial_2\Usq\le0\ \text{ on }\{x_2=\tfrac12\}.\label{eq:Vnormal}
\end{align}
Next, $\partial_2\Usq<0$ in $\hat Q^+$. The function $\partial_2\Usq$ is harmonic in $\hat Q^+$. We have $\partial_2\Usq=0$ on $\{x_1=\pm\frac12\}$ by Lemma~\ref{lem:nodal}\,(i), since $\partial_2$ is tangential there, and on $\{x_2=0\}\setminus\{0\}$ by symmetry; on $\{x_2=\frac12\}$, $\partial_2\Usq\le0$ by \eqref{eq:Vnormal}. Near the origin, $\partial_2\Usq=-x_2\rho^{-n}+\partial_2(\Usq-g)$, where $\rho$ is the distance from the origin, and $\partial_2(\Usq-g)$ is smooth and odd in $x_2$, so $|\partial_2(\Usq-g)|\le Cx_2$; hence $\partial_2\Usq<0$ on $\{\rho=\varepsilon,\ x_2>0\}$ for small $\varepsilon$. The maximum principle in $\hat Q^+\setminus\bar B_\varepsilon$ gives $\partial_2\Usq\le0$, and $\partial_2\Usq<0$ by the strong maximum principle. Since $\partial_2\Usq=0$ on $\Sigma$, it follows that
\begin{align}
\partial_1\partial_2\Usq\ge0\qquad\text{on }\Sigma .\label{eq:Vmixed}
\end{align}

\medskip
\textit{Step 2: $\Psi>0$.} The function $w$ is harmonic in $\hat{\mathsf T}$. We have $w=0$ on $\{x_2=0\}$ by symmetry, and on the diagonal $\{x_1=x_2\}$ by the symmetry $x_1\leftrightarrow x_2$. On $\Sigma$, $\partial_2\Usq=0$ by Lemma~\ref{lem:nodal}\,(i), so
\begin{align}
w=-x_2\,\partial_1\Usq\lupref{eq:Vnormal}{\ge}0,\qquad\Psi=-\partial_1\Usq\qquad\text{on }\Sigma .\label{eq:Vface}
\end{align}
The maximum principle gives $w\ge0$ in $\hat{\mathsf T}$. Moreover $w\not\equiv0$ in $\hat{\mathsf T}$: otherwise, by analyticity, $w=0$ in $\hat B_1$, and $\Usq$ would be radially symmetric there; but $\Usq(\frac12,0)=0$ and $\Usq\ne0$ at $\frac12(\cos\frac\pi4,\sin\frac\pi4)$ by Step~1. The strong maximum principle gives $w>0$, that is $\Psi>0$.

\medskip
\textit{Step 3: $\partial_2\Psi<0$ and $\partial_1\Psi>0$.} From $w=x_2\Psi$ and $\Delta w=0$,
\begin{align*}
0=\Delta(x_2\Psi)=x_2\,\Delta\Psi+2\,\partial_2\Psi,\qquad\text{so}\qquad L\Psi=0,\quad L:=\Delta+\frac2{x_2}\,\partial_2 .
\end{align*}
The coefficient $\frac2{x_2}$ is smooth in $\hat{\mathsf T}$, so the maximum principle for $L$ applies in $\hat{\mathsf T}_\delta:=\hat{\mathsf T}\cap\{x_2>\delta\}$, $\delta>0$. Differentiating $L\Psi=0$ in $x_1$ and in $x_2$ gives
\begin{align*}
L(\partial_1\Psi)=0,\qquad\Big(L-\frac2{x_2^2}\Big)(\partial_2\Psi)=0 .
\end{align*}
The boundary of $\hat{\mathsf T}_\delta$ consists of parts of the diagonal, of the face and of $\{x_2=\delta\}$. On the first two:
\begin{enumerate}
\item on the diagonal $\{x_1=x_2\}$: $\partial_2\Psi\le0$ and $\partial_1\Psi\ge0$, since $\Psi=0$ there and $\Psi>0$ in $\hat{\mathsf T}$ by Step~2;
\item on the face $\Sigma$: $\partial_2\Psi\le0$ and $\partial_1\Psi\ge0$. Indeed, $\partial_2\Psi=-\partial_1\partial_2\Usq\le0$ by \eqref{eq:Vface} and \eqref{eq:Vmixed}. Moreover $\Usq=0$ on the plane $\{x_1=\frac12\}$, so $\partial_2\Usq=\partial_2^2\Usq=\partial_3^2\Usq=0$ there, hence $\partial_1^2\Usq=0$ by harmonicity, and
\begin{align*}
\partial_1\Psi=\frac1{x_2}\big(\partial_2\Usq+x_1\,\partial_1\partial_2\Usq-x_2\,\partial_1^2\Usq\big)=\frac1{2x_2}\,\partial_1\partial_2\Usq\lupref{eq:Vmixed}{\ge}0\qquad\text{on }\Sigma .
\end{align*}
\end{enumerate}
On $\{x_2=\delta\}$ we argue separately. Since $\Psi$ is smooth and even in $x_2$, $\partial_2\Psi=0$ on the axis $\{x_2=0\}$, so $\sup_{\{x_2=\delta\}}\partial_2\Psi\to0$ as $\delta\to0$. The zeroth-order term of $L-\frac2{x_2^2}$ is nonpositive, so the maximum principle gives $\partial_2\Psi\le\max\{0,\sup_{\{x_2=\delta\}}\partial_2\Psi\}$ in $\hat{\mathsf T}_\delta$, and $\delta\to0$ gives $\partial_2\Psi\le0$. For $\partial_1\Psi$ we have no information on the axis, and we use the barrier $x_2^{-1}$, which satisfies $L(x_2^{-1})=\frac2{x_2^3}-\frac2{x_2^3}=0$ and tends to $+\infty$ at the axis. For $\varepsilon>0$, the function $\partial_1\Psi+\varepsilon x_2^{-1}$ is positive on $\{x_2=\delta\}$ for small $\delta$, since $\partial_1\Psi$ is bounded, and nonnegative on the diagonal and the face. By the minimum principle it is nonnegative in $\hat{\mathsf T}_\delta$. Letting $\delta\to0$ and then $\varepsilon\to0$ gives $\partial_1\Psi\ge0$.

If $\partial_2\Psi$ or $\partial_1\Psi$ vanished at an interior point, it would vanish identically by the strong maximum principle, and $\Psi$ would not depend on $x_2$, resp. on $x_1$; both contradict $\Psi=0$ on the diagonal and $\Psi>0$ in $\hat{\mathsf T}$. Hence $\partial_2\Psi<0$ and $\partial_1\Psi>0$ in $\hat{\mathsf T}$.
\end{proof}

\medskip
Lemmas~\ref{lem:Vrep} and~\ref{lem:Vsign} give the monotonicity of the ray densities.
\begin{theorem}[Monotonicity of the ray densities]\label{thm:V}
In both models:
\begin{enumerate}
\item\label{V:jr} $j_r$ is strictly increasing on $[0,\frac\pi4]$;
\item\label{V:eh} $\eh$ is strictly decreasing on $(0,\frac\pi4]$.
\end{enumerate}
\end{theorem}

\begin{proof}[Proof of Theorem~\ref{thm:V}]
For $0<s<1$ and $0<y<\frac12$ the point $(\frac s2,sy)$ lies in $\mathsf T$. By Lemma~\ref{lem:Vsign} the integrands in \eqref{eq:jrprime} and \eqref{eq:ehprime} are positive and negative, respectively, so $\frac{dj_r}{dy}>0$ and $\frac{d\eh}{dy}<0$ for $0<y<\frac12$. Since $y=\frac12\tan\theta$ is strictly increasing in $\theta$, this gives \ref{V:jr} and \ref{V:eh}.
\end{proof}

\begin{proof}[Proof of Proposition~\ref{prop:reduction}]
\textit{(i):} By Theorem~\ref{thm:V}\,\ref{V:jr}, $j_r$ is strictly increasing, and $\beta=j_r(\frac\pi4)$.

\medskip
\textit{(ii):} In the angle $\omega$, the integrand of $F$ has a square-root singularity at $\delta=\frac12$. We remove it by measuring position along the face. Fix $\delta\in[\frac12,R)$ and let $\eta\ge0$ be the distance from the foot of the perpendicular, so that $\tan\omega=\eta/\delta$, $d\omega=\delta\,d\eta/(\delta^2+\eta^2)$ and $t^2=\delta^2+\eta^2$. The matched ray of $Q$ leaves $Q$ at $(\frac12,y)$ with $y=\frac12\tan\theta$, and
\begin{align}
u:=y^2\lupref{eq:t}{=}\delta^2-\tfrac14+\eta^2\in[0,\tfrac14],\qquad j_\theta(\theta)\,\dot\theta^2\lupupref{eq:thetatheta}{eq:eh}{=}\frac{\eta^2}{\delta^2}\,\eh(\theta).\label{eq:u}
\end{align}
The endpoint $\omega=a(\delta)$ corresponds to $\eta=\eta_\delta:=\sqrt{\frac12-\delta^2}$. Hence
\begin{align}
F(\delta)=2\int_0^{\eta_\delta}f\,\kappa\,d\eta,\qquad f=\beta-j_r+\frac{\eta^2}{\delta^2}\eh,\qquad \kappa=\frac\delta{\delta^2+\eta^2},\label{eq:Fface}
\end{align}
with $j_r$ and $\eh$ evaluated at $u$. By Lemma~\ref{lem:Vrep}, $j_r$ and $\eh$ are $C^1$ in $u$, so \eqref{eq:Fface} has no singularity at $\delta=\frac12$, and $F\in C^1([\frac12,R))$.
At $\eta=\eta_\delta$ we have $u=\frac14$, $\theta=\frac\pi4$, $j_r=\beta$ and $\eh=0$, so $f\kappa=0$ there and
\begin{align*}
F'(\delta)=2\int_0^{\eta_\delta}\partial_\delta(f\kappa)\,d\eta .
\end{align*}
With $\partial_\delta u=2\delta$,
\begin{align*}
\partial_\delta f=-2\delta\,\partial_uj_r+\frac{2\eta^2}\delta\,\partial_u\eh-\frac{2\eta^2}{\delta^3}\eh,\qquad \partial_\delta\kappa=\frac{\eta^2-\delta^2}{(\delta^2+\eta^2)^2}.
\end{align*}
Now $f\ge0$ by Theorem~\ref{thm:V}\,\ref{V:jr} and $\eh\ge0$ by \eqref{eq:e} and \eqref{eq:eh}; $\partial_\delta\kappa\le0$ because $\eta\le\eta_\delta\le\delta$ for $\delta\ge\frac12$; $\partial_u\eh\le0$ by Theorem~\ref{thm:V}\,\ref{V:eh}; and $-\eh\eta^2/\delta^3\le0$. Hence $\partial_\delta(f\kappa)\le-2\delta\kappa\,\partial_uj_r$, which gives
\begin{align}
F'(\delta)\le-4\delta^2\int_0^{\eta_\delta}\frac{\partial_uj_r(u)}{\delta^2+\eta^2}\,d\eta\qquad(\tfrac12\le\delta<R);\label{eq:Fprime}
\end{align} the right-hand side is negative for $\delta<R$ by Theorem~\ref{thm:V}\,\ref{V:jr}. Continuity at $R$ follows from $\eta_R=0$, since $f\kappa$ is bounded. Hence $F$ is continuous on $[\frac12,R]$ with $F'<0$ on $[\frac12,R)$, so it is strictly decreasing there, and $F'(\frac12)<0$. As $F(R)=0$, this gives $\Fsq>0$, and $F(\delta)=0<\Fsq$ for $\delta\ge R$.
\end{proof}

\subsection{Conclusion of the proofs}\label{sec:proofs}\label{sec:proofsAB}
We combine Steps~1 to~3 of Section~\ref{subsec:idea}: the screening-cell bound (Theorem~\ref{thm:oppcell}), the planarity count (Lemma~\ref{lem:planar}), the cell inequality (Proposition~\ref{prop:cell}) and the ray inequalities (Proposition~\ref{prop:reduction}).

\begin{proposition}[Energy bound]\label{prop:bound}
Let $\Lambda$ and $(X,q)$ be as in Theorem~\ref{thm:main}, and let $\Gamma$, $\ell_b$ be as in Definition~\ref{def:opp} and $W_{ij}$ as in \eqref{eq:W}. Then
\begin{align}
\EE(X)&\ge4\pi\beta N-2\sum_{b\in\Gamma}F(\tfrac12\ell_b)+\sum_{\text{like}}W_{ij}\label{eq:B1}\\
&=N\esq+2\Fsq(4N-|\Gamma|)+2\sum_{b\in\Gamma}\big(\Fsq-F(\tfrac12\ell_b)\big)+\sum_{\text{like}}W_{ij}\ \ge\ N\esq ,\label{eq:maincond}
\end{align}
with equality if and only if $(X,q)$ is a rotated and translated checkerboard $\CC$ on a compatible torus.
\end{proposition}
\begin{proof}
Inequality \eqref{eq:B1} follows from \eqref{eq:oppcell} and the middle part of \eqref{eq:cell}, applied to the ray cells $D_i$ with $\delta_k=\frac12|x_k-x_i|$, $k\in N_i$ (Lemma~\ref{lem:oppbasic}(i)), summed over $i\in X$ with \eqref{eq:bookkeeping}. The identity in \eqref{eq:maincond} uses
\begin{align*}
4\pi\beta N\upref{eq:betagamma}{=}N\esq+8N\Fsq.
\end{align*}
The three remainder terms are nonnegative by \eqref{eq:planar}, Proposition~\ref{prop:reduction}\,\ref{red:F} and $W_{ij}\ge0$.

\medskip
It remains to characterize equality. The checkerboard on a compatible torus has $\EE=N\esq$ by \eqref{eq:compatible}, and it satisfies \eqref{eq:H} since its lift is a rotated and translated copy of $\Z^2$. Conversely, suppose $\EE(X)=N\esq$. Then $|\Gamma|=4N$, and
\begin{align*}
F(\tfrac12\ell_b)=\Fsq\quad\text{for all bonds},
\end{align*}
so $\ell_b=1$ by the strict form of Proposition~\ref{prop:reduction}\,\ref{red:F}. All inequalities in \eqref{eq:cell} for the cells $D_i$ are equalities, all faces are at distance $\frac12$, and their sectors have full width $\frac\pi2$. Equality in \eqref{eq:pointwise} requires $f_k=0$ almost everywhere on overlaps of sectors. But
\begin{align*}
f_k(\omega)\ge\beta-j_r(\theta)>0
\end{align*}
in the interior of $S_k$ by the strict form of Proposition~\ref{prop:reduction}\,\ref{red:jr}. Hence the sectors have disjoint interiors, so $n_i\le4$, and $\sum_in_i=2|\Gamma|=8N$ forces $n_i=4$ for all $i$, with four neighbors at distance $1$ in orthogonal directions $\pm v,\pm v^\perp$. If $x_k=x_i+v$ is a neighbor, its own orthogonal frame contains $-v$, hence equals $\{\pm v,\pm v^\perp\}$. Propagating, $\tilde X\supset x_i+\Z v+\Z v^\perp$ with alternating charges. Every point of $\R^2$ has distance at most $\frac{\sqrt2}2<1$ from this square lattice, so by the hard core there are no further ions. $\Lambda$-periodicity of the charged set gives compatibility by Lemma~\ref{lem:compatible}.
\end{proof}

\medskip

The three remainder terms in \eqref{eq:maincond} control three kinds of defects with explicit constants: missing bonds, stretched bonds and overlapping like cells. Stretching is controlled to first order, since $\Fsq-F(\frac\ell2)$ grows linearly in $\ell-1$ by $F'(\frac12)<0$ (Proposition~\ref{prop:reduction}\,\ref{red:F}). Two things are not controlled by the first two terms. First, an ion with more than four bonds lowers its own cell bound and is paid for only through the global count \eqref{eq:planar}; locally, six unit rhombi with angles $\frac\pi3$ around an ion are compatible with \eqref{eq:H}. Second, shear is not controlled: under a shear of the checkerboard the bond graph and the bond lengths do not change.

In particular, since the last two remainder terms in \eqref{eq:maincond} are nonnegative and $\Fsq>0$ by Proposition~\ref{prop:reduction}\,\ref{red:F}, every missing bond costs at least $2\Fsq$:
\begin{align}
2\Fsq\,(4N-|\Gamma|)\le\EE(X)-N\esq .\label{eq:stab}
\end{align}

\medskip
The right-hand side of \eqref{eq:B1} has the form ``constant per ion plus a short-range attraction $\Phi(\ell)=-2F(\ell/2)\in[-2\Fsq,0]$ between opposite ions at distance $\ell\in[1,\sqrt2)$''. This is a sticky-disc problem of Heitmann--Radin type~\cite{HR}, restricted to bipartite bond graphs. It is not a translation-invariant pair interaction, since $\Phi$ acts only on opposite pairs of the planar bond graph.

\begin{proof}[Proof of Theorem~\ref{thm:main}]
In both models, Proposition~\ref{prop:bound} gives \eqref{eq:thmmain} and the equality case. The value of $\esq$ is \eqref{eq:esqsq}, and the digits of $\Msq$ are certified in Theorem~\ref{thm:const}.
\end{proof}

\medskip
For the lower bound in Theorem~\ref{cor:large} we count the bonds of a finite cluster. For a finite configuration $X\subset\R^2$ its bond graph $\Gamma$ is defined as in Definition~\ref{def:opp}, with $\Lambda=\{0\}$.

\begin{lemma}[Missing bonds of finite clusters]\label{lem:missing}
Let $X\subset\R^2$ be a finite configuration of $2N$ charges $\pm1$ with pairwise distances at least $1$. Let $c$ be the number of connected components of its bond graph $\Gamma$, isolated ions included, and $p$ the number of edges of the boundary walk of the unbounded face of $\Gamma$. Then
\begin{align}
4N-|\Gamma|\ \ge\ 2c+\tfrac12p\ \ge\ \tfrac12\sqrt N .\label{eq:eulerfinite}
\end{align}
\end{lemma}
\begin{proof}
By Lemma~\ref{lem:planar}, Step~1, $\Gamma$ is a plane straight-line graph, and it is bipartite. Let $\mathsf F$ be the number of its faces. Euler's formula gives $\mathsf V-|\Gamma|+\mathsf F=1+c$ with $\mathsf V=2N$. The boundary of every bounded face contains a cycle, which has length at least $4$ since $\Gamma$ is bipartite. Since every edge is traversed twice by the face boundaries, $2|\Gamma|\ge4(\mathsf F-1)+p$, which gives the first inequality in \eqref{eq:eulerfinite}.
It remains to bound the number of ions by $c$ and $p$. Let $\Omega$ be the complement of the closure of the unbounded face. An ion is isolated, or lies on the boundary walk of the unbounded face, or lies in $\Omega$. There are at most $c$ isolated ions and at most $p$ ions on the boundary walk. An edge has length less than $\sqrt2$ and endpoints at distance at least $1$ from every other ion, so it has distance at least $\sqrt{1-\frac12}>\frac12$ from every ion that is not an endpoint. Hence the discs $B_{1/2}(x)$ of the ions $x\in\Omega$ are disjoint and contained in $\Omega$. The boundary of $\Omega$ consists of edges of the boundary walk, so its length is at most $\sqrt2p$, and the isoperimetric inequality gives $\frac\pi4\#(X\cap\Omega)\le|\Omega|\le\frac{2p^2}{4\pi}$. Altogether
\begin{align*}
2N\le c+p+\frac{2p^2}{\pi^2}.
\end{align*}
If $c\ge\frac N2$, then $2c\ge N\ge\frac12\sqrt N$. Otherwise $p\ge1$ and $\frac32N<p+\frac{2p^2}{\pi^2}\le\frac54p^2$, so $p\ge\sqrt N$ and $\frac12p\ge\frac12\sqrt N$.
\end{proof}

\begin{proof}[Proof of Theorem~\ref{cor:large}\,\ref{cor:large:i} and of the lower bound in \ref{cor:large:ii}]
Let $X$ be a finite configuration of $2N$ charges satisfying \eqref{eq:neutral} and \eqref{eq:H}. By Lemma~\ref{lem:thermo}, $X$ satisfies \eqref{eq:H} on $\R^2/L\Z^2$ for large $L$. For $L$ large no bond joins $X$ to one of its periodic images, so the bonds per period are the bonds of $X$. By \eqref{eq:stab} and Lemma~\ref{lem:missing},
\begin{align*}
\EE_{L\Z^2}(X)-N\esq\ \upref{eq:stab}{\ge}\ 2\Fsq\,(4N-|\Gamma|)\ \lupref{eq:eulerfinite}{\ge}\ \Fsq\,(4c+p)\ \lupref{eq:eulerfinite}{\ge}\ \Fsq\sqrt N .
\end{align*}
Letting $L\to\infty$ and using \eqref{eq:thermo} gives \eqref{eq:largei}, and the infimum over $X$ gives the lower bound in \eqref{eq:large}. The upper bound is proved in Appendix~\ref{app:large}.
\end{proof}

\appendix
\section*{Appendix}
\setcounter{section}{1}
\renewcommand{\thesection}{A}
\setcounter{theorem}{0}\setcounter{equation}{0}
\subsection{Green functions}\label{app:green}

We prove the two lemmas on Green functions of Section~\ref{sec:setting}. The arguments are standard; we treat both models together, give the steps that are specific to the unbounded sets $\hat\T=\T\times\R$ and $\hat\Ome=\Ome\times\R$ of the Coulomb model, and refer to~\cite{GT} for the classical facts.

\paragraph{Proof of Lemma~\ref{lem:fourier}}\label{app:fourier}
We write $f=\sum_{k\in\Lambda^*}c_k(f)e^{ik\cdot x}$ for the Fourier series on $\T$, so $c_k(\delta_0)=|\T|^{-1}$. In the log-gas model, \eqref{eq:GreenT} gives $|k|^2c_k(\mathcal G)=2\pi|\T|^{-1}$ for $k\ne0$, and $c_0(\mathcal G)=0$ by the zero mean. In the Coulomb model, $c_k=c_k(\mathcal G(\cdot,x_3))$ solves
\begin{align*}
-c_k''+|k|^2c_k=4\pi|\T|^{-1}\delta(x_3)\quad(k\ne0),\qquad -c_0''=0,
\end{align*}
since the point charge and the background cancel in the mode $k=0$. With $c_k\to0$ as $|x_3|\to\infty$ this gives $c_k=2\pi(|\T||k|)^{-1}e^{-|k||x_3|}$ and $c_0=0$. Conversely, the series with these coefficients solves \eqref{eq:GreenT}, so $\mathcal G$ exists and is unique. In the log-gas model $G=\mathcal G$, which proves \eqref{eq:GLambda}.

\medskip
For the regularity let $K:=\mathcal G$ if $n=2$ and $K:=\mathcal G-2\pi|\T|^{-1}|x_3|$ if $n=3$, which removes the kink of $\mathcal G$ across $\{x_3=0\}$ in the Coulomb model. Since $\Delta|x_3|=2\delta(x_3)$ and $-\Delta g=\sig_{n-1}\delta_{\hat0}$, \eqref{eq:GreenT} gives
\begin{align*}
-\Delta K=-\Delta g-\begin{cases}2\pi|\T|^{-1}&\text{if }n=2,\\0&\text{if }n=3\end{cases}\quad\text{in }\mathcal D'(\hat\T).
\end{align*}
So $-\Delta K$ is constant on $\hat\T\setminus\{\hat0\}$ and $-\Delta(K-g)$ is constant near $\hat0$, and by elliptic regularity $K$ is smooth on $\hat\T\setminus\{\hat0\}$ and $K-g$ is smooth near $\hat0$. As $G=K(\cdot,0)$, $G$ is smooth on $\T\setminus\{0\}$ and $G-g$ is smooth near $0$.

\medskip
In the Coulomb model, \eqref{eq:GLambda} follows from the coefficients of $\mathcal G$ as $x_3\to0$. By the regularity of $K-g$, $|\mathcal G(x,x_3)|\le|x|^{-1}+C$ near $\hat0$, and $|x|^{-1}$ is integrable on $\T$. So $\mathcal G(\cdot,x_3)\to G$ in $L^1(\T)$ as $x_3\to0$ by dominated convergence, and $c_k(G)=\lim_{x_3\to0}c_k(\mathcal G(\cdot,x_3))$, which is \eqref{eq:GLambda}. We also note that $c_0(G)=0$, so $\int_\T G=0$ in both models.

\paragraph{Proof of Lemma~\ref{lem:green}}
Let $\Ome\CUS\R^2$, $x\in\Ome$, $X_0=\hat x$, let $\chi$ be a cutoff as in Definition~\ref{def:greencell}, and let $\lambda_1>0$ be the first Dirichlet eigenvalue of $-\Delta$ in $\Ome$. The Poincar\'e inequality of $\Ome$, applied on horizontal slices in the Coulomb model, gives
\begin{align}
\|v\|_{L^2(\hat\Ome)}^2\le\lambda_1^{-1}\|\nabla v\|_{L^2(\hat\Ome)}^2\qquad(v\in W^{1,2}_0(\hat\Ome)),\label{eq:poincarecol}
\end{align}
so the Dirichlet form is an equivalent inner product on $W^{1,2}_0(\hat\Ome)$.

\medskip
\textit{Existence and uniqueness:} The function $G_0:=-(1-\chi)g(\cdot-X_0)$ is smooth and lies in $W^{1,2}(\hat\Ome)$; in the Coulomb model $|G_0|\le|x_3|^{-1}$ and $|\nabla G_0|\le|x_3|^{-2}$ for large $|x_3|$. By the Riesz representation theorem there is a unique $v_0\in W^{1,2}_0(\hat\Ome)$ such that $H_\Ome(\cdot,x):=G_0+v_0$ is weakly harmonic, hence harmonic, in $\hat\Ome$. Then $\psi_\Ome(\cdot,x):=g(\cdot-X_0)+H_\Ome=\chi g(\cdot-X_0)+v_0$ solves \eqref{eq:Greeneq}, $\nabla\psi_\Ome\in L^2(\hat\Ome\setminus B_\varepsilon(X_0))$ for every $\varepsilon>0$, and the extension by $0$ lies in $W^{1,2}_{\mathrm{loc}}(\R^n\setminus\{X_0\})$. Two solutions, also with different cutoffs, differ by a harmonic function in $W^{1,2}_0(\hat\Ome)$, which vanishes.

\medskip
\textit{(i):} Testing the harmonicity of $\psi_\Ome$ with $\psi_-\in W^{1,2}_0(\hat\Ome)$, which vanishes near $X_0$, gives $\psi_\Ome\ge0$, and the strong maximum principle gives $\psi_\Ome>0$. If $g(\cdot-X_0)\ge0$ in $\hat\Ome$, then $G_0\le0$, so $0\le(H_\Ome)_+\le(v_0)_+$, and testing with $(H_\Ome)_+\in W^{1,2}_0(\hat\Ome)$ gives $H_\Ome\le0$, that is, $\psi_\Ome\le g(\cdot-X_0)$.

\medskip
\textit{(ii):} Testing with $\eta\min\{\psi_\Ome/\delta,1\}$, $0\le\eta\in C_c^\infty(\R^n\setminus\{X_0\})$, and letting $\delta\to0$ gives $\Delta\psi_\Ome\ge0$ in $\mathcal D'(\R^n\setminus\{X_0\})$, for every $\Ome$. For convex $\Ome$ it remains to show $H_\Ome(Y)\to G_0(P)$ as $Y\to P\in\partial\hat\Ome$. Let $\mathbf n$ be the outer normal of a supporting line of $\Ome$ at the projection of $P$, $C=P+\hat{\mathbf n}$, and $b(Y):=\log|Y-C|$ for $n=2$, $b(Y):=1-|Y-C|^{-1}$ for $n=3$. Since $|Y-C|^2\ge1+|Y-P|^2$ on $\overline{\hat\Ome}$, $b$ is a barrier at $P$, and comparing $H_\Ome$ with $G_0(P)\pm(\varepsilon+Kb)$ by the weak maximum principle~\cite[Theorem~8.1 and Section~2.8]{GT} gives the claim. On the unbounded $\hat\Ome$ of the Coulomb model the weak maximum principle applies, since $G_0\to0$ and $b\to1$ as $|x_3|\to\infty$, so the positive parts of the differences, shifted by $\delta>0$, lie in $W^{1,2}_0(\hat\Ome)$.

\medskip \textit{(iii):} By (ii), $\nu:=\sig_{n-1}\delta_{X_0}+\Delta\psi_\Ome$
is a nonnegative Radon measure carried by $\partial\hat\Ome$. Testing with
  $\tilde\chi(y)\eta(x_3/Z)$, where $\tilde\chi=1$ near $\bar\Ome$,
  $\eta\in C_c^\infty(\R)$ with $0\le\eta\le1$ and $\eta=1$ on $[-1,1]$, and
  $Z\ge1$ (with $\tilde\chi$ alone in the log-gas model), gives
$\nu(\partial\hat\Ome)=\sig_{n-1}$; in the Coulomb model the error is at most
$CZ^{-2}\int_{\Ome\times\{Z\le|x_3|\le2Z\}}|x_3|^{-1}\,dX\le CZ^{-2}$ by
(i). Identity \eqref{eq:greencol} holds for $\xi\in C_c^\infty(\R^n)$ by
definition of $\nu$, and in general by density; in the Coulomb model the cutoff
$\eta(x_3/Z)$ is removed using $\nabla\psi_\Ome\in L^2(\{|x_3|\ge1\})$. If
$\partial\Ome$ is piecewise smooth, then
$\nu=|\partial_{\mathbf n}\psi_\Ome|\,\mathcal H^{n-1}$ on the smooth pieces,
where $\psi_\Ome$ is smooth up to the boundary. The corners $p$ of $\Ome$ (in
the Coulomb model the edges $\{p\}\times\R$) carry no flux: \eqref{eq:greencol}
with $\xi=\zeta_\varrho:=\min\{1,\log_+(\varrho/|y-p|)/\log(1/\varrho)\}$ (times
$\eta(x_3/Z)$) and $\int|\nabla\zeta_\varrho|^2=2\pi/\log\frac1\varrho$ give
\begin{align*}
\nu(\{p\})\le\int\zeta_\varrho\,d\nu=-\int\nabla\psi_\Ome\cdot\nabla\zeta_\varrho\le\|\nabla\psi_\Ome\|_{L^2(B_\varrho(p))}\|\nabla\zeta_\varrho\|_{L^2}\to0\quad(\varrho\to0).
\end{align*}

\subsection{Ray identities}\label{app:rayC}
The next lemma shows that the limit in the definition \eqref{eq:jr} of $j_r$ exists and expresses $j_r$ through the regular part $\Usq^{\mathrm{reg}}$. We use $P_\varepsilon$ as before Definition~\ref{def:raydens}.
\begin{lemma}[Ray identity]\label{lem:rayid}
The limit in \eqref{eq:jr} exists uniformly in $\theta\in[0,\frac\pi4]$, and
\begin{align}
4\pi j_r(\theta)=\ell_n(t)-\int_0^t\big\langle(\partial_r\Usq^{\mathrm{reg}})^2+(\partial_3\Usq^{\mathrm{reg}})^2\big\rangle\,r\,dr,\label{eq:jrR}
\end{align}
where $\ell_2(t):=\log t$ and $\ell_3(t):=-\frac\pi{4t}$.
\end{lemma}

\begin{proof}[Proof of Lemma~\ref{lem:rayid}]
We treat both models at once; in the log-gas model the variable $x_3$ and the terms with $\partial_3$ are absent. Write $\Usq=g+h$ with $h:=\Usq^{\mathrm{reg}}$ and $\rho=|(r,x_3)|$, so $g=-\log\rho$ resp. $g=\rho^{-1}$, and $h(0)=\esq$ by \eqref{eq:esqsq}. All charges of $\CC$ other than the one at the origin have distance at least $1$ from the origin, resp. from the $x_3$-axis, so $h$ is harmonic in $\hat B_1$. In the Coulomb model, by \eqref{eq:UsqM1} $\Usq$ and its derivatives decay exponentially as $|x_3|\to\infty$, uniformly on a neighborhood of $\bar Q$; since $\nabla h=\nabla\Usq-\nabla\rho^{-1}$, $h$ and $\nabla h$ are bounded on $\{r\le R\}\times\R$, and $|\nabla h|=O(|x_3|^{-2})$.

Fix $\theta$, let $t=t(\theta)$ and write $\nabla=(\partial_r,\partial_3)$. Since $g$ does not depend on the angle,
\begin{align*}
(\partial_r\Usq)^2+(\partial_3\Usq)^2=|\nabla g|^2+2\nabla g\cdot\nabla h+|\nabla h|^2 ,
\end{align*}
and we integrate the three terms over $P_\varepsilon$.

\medskip
\textit{Step 1: The singular term.} In the log-gas model $\int_\varepsilon^tr^{-1}dr=g(\varepsilon)+\log t$. In the Coulomb model, with $r=\rho\sin\phi$, $x_3=\rho\cos\phi$ and since $\{r\ge t\}\subset\{\rho>\varepsilon\}$,
\begin{align*}
\int_{P_\varepsilon}\rho^{-4}=\int_0^{\frac\pi2}\!\!\int_\varepsilon^\infty\rho^{-2}\sin\phi\,d\rho\,d\phi-\int_t^\infty\!\!\int_0^\infty\frac{r\,dx_3}{(r^2+x_3^2)^2}\,dr=\frac1\varepsilon-\int_t^\infty\frac\pi{4r^2}\,dr=g(\varepsilon)-\frac\pi{4t}.
\end{align*}
So in both models $\int_{P_\varepsilon}|\nabla g|^2=g(\varepsilon)+\ell_n(t)$.

\medskip
\textit{Step 2: The cross term.} Since $g$ is harmonic for $\rho>0$ and does not depend on the angle, $\operatorname{div}(r\nabla g)=r\Delta g=0$, so $r\nabla g\cdot\nabla h=\operatorname{div}(h\,r\nabla g)$. We apply the divergence theorem on $P_\varepsilon\cap\{x_3<Z\}$ and let $Z\to\infty$. The flux vanishes on $\{r=0\}$ because of the factor $r$, on $\{x_3=0\}$ since $\partial_3g=0$ there, and on $\{x_3=Z\}$ it is $O(Z^{-2})$. On $\{r=t\}$ we have $\Usq=0$ by Lemma~\ref{lem:nodal}\,(i), so $h=-g$, and the flux is $-t\langle g\,\partial_rg\rangle(t)=-\ell_n(t)$: in the log-gas model $t\,g\,\partial_rg=\log t$, and in the Coulomb model $t\int_0^\infty\rho^{-1}\partial_r\rho^{-1}dx_3=-t^2\int_0^\infty\rho^{-4}dx_3=-\frac\pi{4t}$. On the inner boundary, the point $r=\varepsilon$ resp. the arc $\{\rho=\varepsilon\}$ with outer normal $-e_\rho$, $r=\varepsilon\sin\phi$, arc length $\varepsilon\,d\phi$ and $\partial_\rho g=-\varepsilon^{1-n}$, the flux is $h(\varepsilon e^{i\theta})$ resp. $\int_0^{\pi/2}h(\varepsilon\sin\phi\,e^{i\theta},\varepsilon\cos\phi)\sin\phi\,d\phi$, which tends to $h(0)$ uniformly in $\theta$. Hence
\begin{align*}
2\int_{P_\varepsilon}\nabla g\cdot\nabla h=-2\ell_n(t)+2h(0)+o(1).
\end{align*}

\medskip
\textit{Step 3: Conclusion.} By monotone convergence, $\int_{P_\varepsilon}|\nabla h|^2\to\int_0^tr\langle|\nabla h|^2\rangle\,dr$, uniformly in $\theta$, since $\nabla h$ is bounded (and $O(|x_3|^{-2})$). Adding the three terms gives, uniformly in $\theta$,
\begin{align*}
\int_{P_\varepsilon}\big((\partial_r\Usq)^2+(\partial_3\Usq)^2\big)-g(\varepsilon)=2\esq-\ell_n(t)+\int_0^tr\langle|\nabla h|^2\rangle\,dr+o(1),
\end{align*}
so the limit in \eqref{eq:jr} exists uniformly in $\theta$, and \eqref{eq:jr} gives \eqref{eq:jrR}.
\end{proof}

\begin{proof}[Proof of Lemma~\ref{lem:Vrep}]
All integrands below decay exponentially in $x_3$, uniformly in $\theta$, together with their $\theta$-derivatives, by Lemma~\ref{lem:nodal}\,\ref{lem:nodal:fourier}. So we may differentiate under the integrals and integrate by parts in $x_3$ without boundary terms.

\medskip
\textit{Step 1: Proof of \eqref{eq:ehprime}.} The ray at angle $\theta$ ends at $(\frac12,y)$ on the face, at distance $t=t(\theta)$ from the origin by \eqref{eq:t}. At its point $(\frac s2,sy)=s(\frac12,y)$ we have $r=st$ and $x_2=sy$, so $w=sy\,\Psi$, and $\partial_\theta\Usq=w$. Hence
\begin{align*}
4\pi j_\theta\upref{eq:e}{=}\int_0^t\langle w^2\rangle\,\frac{dr}r=\int_0^1\langle w^2\rangle\,\frac{ds}s=y^2\,I(y),\qquad I(y):=\int_0^1s\,\big\langle\Psi^2\big\rangle\big(\tfrac s2,sy\big)\,ds,
\end{align*}
so $\eh=\frac{I}{16\pi}$ by $\tan^2\theta=4y^2$. Differentiating $I$ gives \eqref{eq:ehprime}.

\medskip
\textit{Step 2: Proof of \eqref{eq:jrprime}.} We compute $\partial_\theta j_r$, where rotations act through $\partial_\theta\Usq=w$, and convert to $y$ at the end with $\frac{dy}{d\theta}=2t^2$. We treat both models at once; in the log-gas model the variable $x_3$ and the terms with $\partial_3$ are absent. We use $\Usq$ itself and the definition \eqref{eq:jr}:
\begin{align*}
4\pi j_r(\theta)=2\esq-\mathcal R(\theta),\qquad\mathcal R(\theta):=\lim_{\varepsilon\to0}\Big(\int_{P_\varepsilon}\big((\partial_r\Usq)^2+(\partial_3\Usq)^2\big)-g(\varepsilon)\Big),
\end{align*}
the renormalized radial energy of $\Usq$ along the ray at angle $\theta$; the subtracted constant $g(\varepsilon)$ does not depend on $\theta$.

We differentiate $\mathcal R$ in $\theta$. The domain $P_\varepsilon$ moves only through its edge $r=t$, with $\partial_\theta t=t\tan\theta$, and $\partial_\theta\partial_r\Usq=\partial_rw$, $\partial_\theta\partial_3\Usq=\partial_3w$. We integrate by parts in $r$ and $x_3$. The boundary terms are zero at $r=0$ because of the factor $r$, in the Coulomb model at $x_3=0$ since $\partial_3\Usq=0$ there by symmetry, and on the arc $\{r^2+x_3^2=\varepsilon^2\}$ (the point $r=\varepsilon$ in the log-gas model) they are $O(\varepsilon)$, since $|\nabla\Usq|=O(\varepsilon^{1-n})$ and $w=O(r)$ there. Since $\Usq$ is harmonic away from the ions, the Laplacian in cylindrical coordinates, multiplied by $r$, gives $\partial_r(r\partial_r\Usq)+r\partial_3^2\Usq=-r^{-1}\partial_\theta^2\Usq=-r^{-1}\partial_\theta w$. Letting $\varepsilon\to0$, this gives
\begin{align*}
\partial_\theta\mathcal R=\Big\langle\partial_\theta t\;t\,(\partial_r\Usq)^2+2t\,\partial_r\Usq\,w\Big\rangle\Big|_{r=t}+\int_0^t\big\langle\partial_\theta(w^2)\big\rangle\,\frac{dr}r ,
\end{align*}
where we used $\partial_3\Usq=0$ at $r=t$. Indeed, the point $r=t$ of the ray is $(\frac12,y,x_3)$, on the face $\{x_1=\frac12\}$, where $\Usq=0$ by Lemma~\ref{lem:nodal}\,(i). So $\nabla\Usq=(\partial_1\Usq,0,0)$, and with $\Psi=-\partial_1\Usq$, $t\cos\theta=\frac12$ and $\tan\theta=2y$,
\begin{align*}
\partial_r\Usq&=\cos\theta\,\partial_1\Usq=-\cos\theta\,\Psi,\qquad w=y\,\Psi,\\
\partial_\theta t\;t\,(\partial_r\Usq)^2+2t\,\partial_r\Usq\,w&=2yt^2\cos^2\theta\,\Psi^2-2yt\cos\theta\,\Psi^2=-\frac y2\,\Psi^2 .
\end{align*}
With $\Psi_f:=\Psi(\frac12,y,\cdot)$ and $4\pi\,\partial_\theta j_r=-\partial_\theta\mathcal R$ we obtain
\begin{align*}
4\pi\,\partial_\theta j_r=\frac y2\big\langle\Psi_f^2\big\rangle-\int_0^t\big\langle\partial_\theta(w^2)\big\rangle\,\frac{dr}r .
\end{align*}
The last integral is the $\theta$-derivative of $4\pi j_\theta=y^2I$ minus the boundary term $\frac{\partial_\theta t}t\langle w^2\rangle|_{r=t}=2y^3\langle\Psi_f^2\rangle$. Since $\frac{dy}{d\theta}=2t^2$ and $\frac y2+2y^3=2yt^2$, this gives
\begin{align*}
4\pi\frac{dj_r}{dy}=y\big\langle\Psi_f^2\big\rangle-\frac d{dy}\big(y^2I\big)=y\Big(\big\langle\Psi_f^2\big\rangle-2I\Big)-y^2I'.
\end{align*}
Finally we integrate by parts along the ray. For $\phi(s):=\langle\Psi^2\rangle(\frac s2,sy)$ we have $\phi(1)-\int_0^12s\,\phi\,ds=\int_0^1s^2\phi'\,ds$ and $\phi'=\langle\Psi(\partial_1\Psi+2y\,\partial_2\Psi)\rangle$, while $I'=2\int_0^1s^2\langle\Psi\,\partial_2\Psi\rangle\,ds$. The terms with $\partial_2\Psi$ cancel, which gives \eqref{eq:jrprime}.

\medskip
\textit{Step 3: Regularity in $u$.} By \eqref{eq:jrprime}, $\frac{dj_r}{dy}$ is $y$ times a continuous function of $y\in[0,\frac12]$. Since $\Psi$ is even in $x_2$, $\partial_2\Psi(x_1,x_2,x_3)=x_2\int_0^1\partial_2^2\Psi(x_1,\tau x_2,x_3)\,d\tau$, so by \eqref{eq:ehprime} also $\frac{d\eh}{dy}$ is $y$ times a continuous function; the integrals over $x_3$ converge uniformly by the decay above. Hence $\partial_u=\frac1{2y}\partial_y$ gives continuous derivatives of $j_r$ and $\eh$ in $u\in[0,\frac14]$.
\end{proof}

\subsection{Square patches}\label{app:large}
We prove the upper bound in \eqref{eq:large}, with $\EE_{\R^2}$ as in \eqref{eq:ER2}. Let $k\ge2$ be even, $N=\frac{k^2}2$, and let $P_k$ be the $k\times k$ patch of the checkerboard, with ions at $x_{ab}=(a,b)$, $0\le a,b<k$, and charges $q_{ab}=(-1)^{a+b}$. It is neutral. Let $S=(-\frac12,k-\frac12)^2$ be the union of the cells $x_{ab}+Q$.

\begin{lemma}[Square patches]\label{lem:patch}
There is a constant $C$ such that for all even $k$
\begin{align*}
\EE_{\R^2}(P_k)\le N\esq+Ck .
\end{align*}
\end{lemma}
\begin{proof}
Let $U:=\sum_jq_jg(\cdot-\hat x_j)$ be the potential of $P_k$ in $\R^n$, $\Omega_\varepsilon:=\R^n\setminus\bigcup_jB_\varepsilon(\hat x_j)$, and for a vector field $E$ let
\begin{align*}
\FF(E):=\lim_{\varepsilon\to0}\Big(\frac1{2\sig_{n-1}}\int_{\Omega_\varepsilon}|E|^2-Nm_\varepsilon\Big).
\end{align*}
As in the proof of Lemma~\ref{lem:EFU}, $\EE_{\R^2}(P_k)=\FF(\nabla U)$; there is no term at infinity, since $P_k$ is neutral, so $U=O(|X|^{1-n})$ and $\nabla U=O(|X|^{-n})$. We use Thomson's principle: if $E-\nabla U$ is square integrable, divergence free in $\mathcal D'(\R^n)$ and smooth near the charges, then $\FF(\nabla U)\le\FF(E)$. Indeed, $|E|^2=|\nabla U|^2+2\nabla U\cdot(E-\nabla U)+|E-\nabla U|^2$, and the integral of the middle term over $\Omega_\varepsilon\cap B_L(0)$ consists of boundary terms, which vanish as $\varepsilon\to0$ and, along a sequence, as $L\to\infty$.

\medskip
We construct $E$. Inside $\hat S$ let $E:=\nabla\Usq$, and let $\mu:=\partial_{\mathbf n}\Usq$ on $\partial\hat S$, with $\mathbf n$ the outer normal of $S$. Each side of $S$ consists of $k$ cell edges, and $k$ is even; we group them into consecutive pairs, $2k$ pairs in total. For a pair we use coordinates $(t,u)$ in the plane in which the pair is $(0,2)\times\{0\}$ and $S$ lies in $\{u>0\}$. By \eqref{eq:odd} and the translations of $\CC$, $\Usq$ is odd under the reflection in the line $\{t=1\}$ through the common corner of the two edges, so $\mu(2-t,x_3)=-\mu(t,x_3)$ and $\Phi(t,x_3):=\int_0^t\mu(\tau,x_3)\,d\tau$ vanishes at $t=0$ and $t=2$. On the box $B:=(0,2)\times(-1,0)$ below the pair let
\begin{align*}
E(t,u,x_3):=\big(\Phi(t,x_3),\,-(1+u)\mu(t,x_3),\,0\big)
\end{align*}
(without $x_3$ in the log-gas model). It is divergence free in $\hat B$, its normal component $E\cdot\mathbf n$ equals $\mu$ on $\partial\hat B\cap\partial\hat S$, and it vanishes on the other faces of $\hat B$. The boxes of different pairs are disjoint and lie outside $\hat S$; outside $\hat S$ and the boxes let $E:=0$. Since $\Usq$ is smooth across the inner cell edges and the normal components of $E$ match on $\partial\hat S$ and on the faces of the boxes, $E-\nabla U$ is divergence free, and it equals $\nabla(\Usq-U)$ near the charges. It is square integrable, since $\mu$ is bounded and, in the Coulomb model, $\nabla\Usq$ and $\mu$ decay like $e^{-\pi\sqrt2|x_3|}$ by Lemma~\ref{lem:nodal}\,\ref{lem:nodal:fourier}.

\medskip
By Lemma~\ref{lem:nodal}\,\ref{lem:nodal:green}, $\Usq=q_j\psi_Q(\cdot-x_j,0)$ in the cell of $x_j$, so each of the $k^2=2N$ cells contributes $\FF_Q(\psi_Q(\cdot,0))=\EE_Q(0)=\frac12\esq$ to $\FF(E)$ (proof of Lemma~\ref{lem:duality} and Corollary~\ref{cor:dirichletcell}). Each box contributes at most $\frac1{2\sig_{n-1}}\int_{\hat B}(\Phi^2+\mu^2)\le C$. Hence
\begin{align*}
\EE_{\R^2}(P_k)=\FF(\nabla U)\le\FF(E)\le N\esq+2Ck .
\end{align*}
\end{proof}

\begin{proof}[Proof of the upper bound in Theorem~\ref{cor:large}]
Let $m=\lfloor\sqrt{N/2}\rfloor$ and $N'=2m^2\le N$, so $N-N'<4m+2\le C\sqrt N$. Take the patch $P_{2m}$, which has $N'$ pairs of ions, and add $M=N-N'$ dimers, each a pair of opposite charges at distance $1$, at mutual distances $D$ tending to infinity. Every component is neutral and of bounded size, so the interaction between two components is $O(D^{-n})$ and tends to $0$ as $D\to\infty$. The energy of a dimer is $-g(1)\le0$ in both models, hence at most $|\esq|+1$ above $\esq$. By Lemma~\ref{lem:patch},
\begin{align*}
\inf_X\EE_{\R^2}(X)\le N'\esq+C\sqrt{N'}+M\,(-g(1))=N\esq+C\sqrt{N'}+M\big(-g(1)-\esq\big)\le N\esq+C\sqrt N.
\end{align*}
\end{proof}

\subsection{Numerical constants}\label{app:constants}
We first compute $\esq$ in closed form in the log-gas model (Corollary~\ref{cor:dirichletcell}).
\begin{lemma}[Conformal radius of the square]\label{lem:confrad}
In the log-gas model, $H_Q(0)=\log\frac{\sqrt2}\varpi$, where $\varpi$ is the lemniscate constant.
\end{lemma}
\begin{proof}
Let $\varphi\colon Q\to B_1(0)$ be the conformal map with $\varphi(0)=0$ and $\varphi'(0)>0$, and let $\Phi=\varphi^{-1}$, so that $r:=\Phi'(0)=1/\varphi'(0)$ is the conformal radius of $Q$ at $0$. The function $-\log|\varphi|$ is harmonic in $Q\setminus\{0\}$, tends to $0$ at $\partial Q$, and satisfies
\begin{align*}
-\log|\varphi(y)|=-\log|y|+\log r+o(1)\qquad\text{as }y\to0,
\end{align*}
since $\varphi(y)=y/r+O(|y|^2)$. By the uniqueness in Lemma~\ref{lem:green}, $\psi_Q(\cdot,0)=-\log|\varphi|$, and therefore $H_Q(0)=\log r$.

It remains to compute $r$. The Schwarz--Christoffel map
\begin{align*}
\Phi(w)=c\int_0^w\frac{dv}{\sqrt{1+v^4}}
\end{align*}
is conformal in $B_1(0)$. Its integrand has singularities of exponent $-\frac12$ at the four points with $v^4=-1$, which lie on $\partial B_1(0)$, so $\Phi$ maps the disc onto a square. The symmetry $\Phi(iw)=i\Phi(w)$ shows that the square is centered at $0$, and $\Phi(\bar w)=\overline{\Phi(w)}$ shows that its sides are parallel to the axes. The points $w=\pm1,\pm i$ go to the midpoints of the sides, so the half side is $cI$ with $I=\int_0^1(1+t^4)^{-1/2}\,dt$. The substitution $t\mapsto\frac1t$ shows $\int_1^\infty(1+t^4)^{-1/2}dt=I$. Hence $I=\frac12\int_0^\infty(1+t^4)^{-1/2}dt=\frac{\varpi}{2\sqrt2}$, by the Beta-function value $\int_0^\infty(1+t^4)^{-1/2}dt=\frac\varpi{\sqrt2}$. Choosing $c=1/(2I)$ gives the side length $1$, so $\Phi(B_1(0))=Q$, and $r=\Phi'(0)=c=\sqrt2/\varpi$. Hence $\esq=H_Q(0)=\log(\sqrt2/\varpi)$.
\end{proof}

The numerical values of the constants are computed in interval arithmetic, with Arb~\cite{Arb} through python-flint 0.9.0.

\begin{theorem}[Certified constants]\label{thm:const}
In the log-gas model
\begin{align}
\beta_2&=-0.0386280181104540122\pm2\cdot10^{-20},\qquad
F_{\cbsq,2}=0.0164964692096776205\pm7\cdot10^{-20},\label{eq:betagammavalues}
\end{align}
and in the Coulomb model
\begin{align}
\Msq&=1.61554262671\pm2.9\cdot10^{-12},\notag\\
\beta_3&=-0.11202138\pm4.2\cdot10^{-9},\qquad F_{\cbsq,3}=0.02598006\pm2.6\cdot10^{-9}.\label{eq:valuesM1}
\end{align}
\end{theorem}

\medskip
In the log-gas model the checkerboard potential has an explicit, rapidly convergent row-sum series. It turns $j_r$ and $\eh$ into power series in $y=\frac12\tan\theta$ with explicit tail bounds, which are evaluated in interval arithmetic. In the Coulomb model the gradient of $\Usq$ is evaluated by an Ewald sum with a rigorous truncation bound, and the ray densities \eqref{eq:jrR}, \eqref{eq:e} by Gauss--Legendre quadrature with error bounds from Bernstein ellipses and an explicit bound for the part with large $x_3$; $\Msq=-H_Q(0)$ is the Ewald sum at the origin. The same computations enclose $j_r'$ and $\eh'$ on $[0,\frac12]$ and confirm the monotonicity in Theorem~\ref{thm:V} independently of its proof. The scripts, their reference logs and a driver script \texttt{run\_all.sh} are provided as supplementary material; Table~\ref{tab:code} lists them. Every computation was repeated on a second computer, with the same results.
\begin{table}[ht]
\centering\small
\begin{tabular}{@{}llll@{}}
\toprule
statement & script & log & time\\
\midrule
Theorem~\ref{thm:const}, log-gas model & \texttt{constants\_loggas.py} & \texttt{constants\_loggas.log} & 5 s\\
Theorem~\ref{thm:const}, Coulomb model & \texttt{constants\_coulomb.py} & \texttt{constants\_coulomb.log} & 5 min\\
\bottomrule
\end{tabular}
\caption{Scripts, logs and running times (wall-clock time, at most two processes).}\label{tab:code}
\end{table}

\medskip
\paragraph{Constants} The following table collects the main constants of the paper. Where both models appear, we index a quantity by the dimension $n$ of Section~\ref{subsec:models}, e.g.\ $\beta_2$ and $\beta_3$. All values are rounded to the last digit shown, and all digits shown are correct. The type ``certified'' means that the value is enclosed in interval arithmetic; the enclosures are given in Theorem~\ref{thm:const}.
\begin{center}
\small
\begin{tabular}{llll}
\toprule
quantity & log-gas, $n=2$ & Coulomb, $n=3$ & type\\
\midrule
$\esq$ & $-0.617386$ & $-1.615543$ & exact \eqref{eq:esqsq} / certified\\
$\Msq$ & -- & $1.61554$ & certified\\
$\varpi=\Gamma(\frac14)^2/(2\sqrt{2\pi})$ & $2.62206$ & -- & exact\\
$\beta_n$ & $-0.0386280$ & $-0.112021$ & certified\\
$\Fsq=F_n(\frac12)$ & $0.0164965$ & $0.0259801$ & certified\\
\bottomrule
\end{tabular}
\end{center}

\closinghead{Acknowledgment}
This project started in discussions with Laurent B\'etermin.  We respect his
decision not to be part of this, now AI-assisted, work. We thank Theresa M.\
Simon for fruitful discussions.
 
\closinghead{AI Declaration} The authors used Anthropic's Claude (Opus 5.5 and
Fable 5.2) and ChatGPT-6 Luna in exploring and verifying proof arguments,
for literature search, and to create parts of the manuscript. All proofs were checked by the authors; they take
full responsibility for the content of the manuscript.

\closinghead{Funding}
 The authors are partially supported by the Deutsche Forschungsgemeinschaft (DFG, German Research Foundation) under Germany's Excellence Strategy EXC 2181/1 -- 390900948 (the Heidelberg STRUCTURES Excellence Cluster). 

\bibliographystyle{amsplain}
\bibliography{ionic-crystallization}

\end{document}